\documentclass[11pt]{article}
\usepackage{amsmath,amssymb,amsthm,amsfonts,mathtools}
\usepackage{geometry}
\usepackage{xcolor}
\usepackage[hidelinks]{hyperref}
\usepackage{cleveref}
\usepackage{bbm}

\newtheorem{theorem}{Theorem}[section]

\newtheorem{proposition}[theorem]{Proposition}

\newtheorem{lemma}[theorem]{Lemma}

\newtheorem*{theorem*}{Theorem}

\newtheorem{corollary}[theorem]{Corollary}
\theoremstyle{definition}

\newtheorem{remark}[theorem]{Remark}

\newcommand{\tr}{\operatorname{Tr}}

\newcommand{\Id}{\mathrm{Id}}

\newcommand{\ic}{\mathrm{i}}

\newcommand{\arctanh}{\mathrm{arctanh}}

\definecolor{darkpurple}{rgb}{0.4, 0, 0.23}

\begin{document}

\title{Geometric functionals of Brownian motion on Hermitian symmetric spaces of compact type}

\author{Alexandre Reber \thanks{Research funded by the European Research Council (ERC) under the European Union's Horizon Europe research and innovation programme (RanGe project, Grant Agreement No. 101199772).}}
\date{}
\maketitle
\begin{abstract}
Stochastic areas and winding processes were first studied by Paul Lévy and Frank Spitzer in the complex plane.
This paper investigates these geometric functionals of the Brownian motion on irreducible Hermitian symmetric spaces of compact type, hence it completes the study of their characteristic functions and long-time asymptotics on simply connected Hermitian symmetric spaces.
The Jordan theoretic realization of the studied spaces provides an affine chart whose complement is polar and in which the transformed spectral values form a compact Heckman-Opdam diffusion of type $BC_r$, where $r$ is the rank of the space.
The Yor's transform is then the central tool used in the present work: changes of measure give exact conditional characteristic functions in terms of ratios of heat kernels with shifted multiplicities.
Under the genus-normalized metric, both processes divided by time converge in distribution to Cauchy laws with scale parameters $n/2$ and $2n$, respectively, where $n$ denotes the complex dimension.
\end{abstract}

\tableofcontents

\newpage

\section{Introduction}

The study of random functionals that reflect geometric and topological characteristics of the underlying space has been a longstanding topic of interest in probability theory.
In this paper, we investigate two such functionals defined for Brownian motion on Hermitian symmetric spaces of compact type: the \emph{stochastic area process}, and, in the tube case, the \emph{Jordan determinant winding process}.
Together with previous works, it completes the study of the characteristic functions and long-time asymptotics of these functionals on simply connected Hermitian symmetric spaces.

\subsection*{Background, motivation, and setting}

Every simply connected Hermitian symmetric space $M$ can be written as a Riemannian product 
\[M = M_0 \times M_{-} \times M_{+}\]
where $M_0$, $M_{-}$, $M_{+}$ are Hermitian symmetric spaces of flat, compact and non-compact type respectively \cite{Helgason1978}. 
It is said to be irreducible if it admits no further product decomposition.
This decomposition reduces the study of Brownian motion to the three irreducible types, and provides a natural setting in which to compare the geometric functionals associated with them.
Although the present paper investigates the compact case, we present the three settings so that a comparison of our results with previous literature for  two others is possible.

The complex plane is the irreducible simply connected model of flat type.
Beyond the flat case, a common description of the irreducible compact and noncompact types is provided by positive Hermitian Jordan triple systems $(V,\{\})$, i.e., a complex vector space $V$ endowed with a triple product.
Let $U/K$ be an irreducible Hermitian symmetric space of compact type, of rank $r$ and complex dimension $n$, and let $G/K$ denote its noncompact dual.
Then (1) the Harish--Chandra realization identifies $G/K$ with a bounded symmetric domain $\Omega\subset V$
, and
(2) the Jordan-theoretic compactification $\mathbf X$ of $V$ identifies with $U/K$, while $V$ itself identifies with an affine chart $U_0$ of $\mathbf X$ \cite{Loos1977,Book_complexdomains}.
These realizations give
\[
    G/K\simeq\Omega\subset V\simeq U_0\subset\mathbf X\simeq U/K.
\]
The structure and dimension of $(V,\{\})$ is described by the constants $a,b,r$ determined by $G/K$ or its dual $U/K$. They are related to the dimension $n$ of $V$ and to a constant $\gamma$ called the genus by
\[
    n:= \dim_{\mathbb C}(V)=r+\frac{r(r-1)}2a+rb,
    \qquad
    \gamma=(r-1)a+b+2.
\]

On each irreducible nonflat factor, the invariant K\"ahler metric is unique up to multiplication by a positive constant.
The genus-normalized Bergman metric on $G/K$ and its compact counterpart on $U/K$ fix this normalization while the complex plane is equipped with its usual Euclidean metric.
In each case, the associated K\"ahler form $\omega$ locally admits a potential $\Phi$, so that
\[
    \omega=i\partial\bar\partial\Phi=d(d^c\Phi),
    \qquad
    \text{where}
    \qquad
    d^c=\frac{1}{2i}(\partial-\bar\partial).
\]
In the above realizations, the corresponding potentials are
\[
    \Phi(z)=
    \begin{cases}
        \frac12|z|^2, & z\in\mathbb C,\\[2pt]
        -\frac12\log N(z,z), & z\in\Omega\subset V,\\[2pt]
        \frac12\log N_c(z,z), & z\in U_0\simeq V,
    \end{cases}
\]
where $N$ and $N_c$ denote the generic norm and the compact generic norm, respectively.

We want to draw the attention of the reader on the fact that some care is required in the compact case, since $U_0$ is only a chart and the K\"ahler form has no global potential on $U/K$.
An essential first step is therefore to prove that $\mathbf X\setminus U_0$ is polar for Brownian motion (Corollary~\ref{cor:polar_complement_big_cell}).
As a consequence, the Jordan coordinates and the potential $\Phi$ are available along the whole path of a Brownian motion started in $U_0$.

The polar decomposition associated with a Jordan frame $(e_1,\ldots,e_r)$ writes each $z\in V$ as
\[
    z=k\cdot\sum_{j=1}^r\lambda_j e_j,
    \qquad k\in K,
    \qquad \lambda_1\geq\cdots\geq\lambda_r\geq0,
\]
where the uniquely determined spectral values $\lambda_j$ generalize matrix singular values.
For a Brownian motion $(Z(t))_{t\geq0}$ with generator $\frac12\Delta$, the radial process are defined through the changes of variables
\[
    \tau_j^{\mathrm{nc}}=\operatorname{arctanh}\lambda_j,
    \qquad
    \tau_j^{\mathrm c}=\arctan\lambda_j.
\]
These are diffusion processes with generators $\frac12\mathcal L_{a,1,2b}$, where $\mathcal L_{a,1,2b}$ is the noncompact, respectively compact, Heckman-Opdam Laplacian of type $BC_r$, with multiplicities $(a,1,2b)$---see \cite{BaudoinReber2026} and
Section~\ref{sec:BM}, Theorem~\ref{spectral diffusion compact}
.
In the noncompact case, the heat kernel has an integral representation involving Heckman--Opdam hypergeometric functions \cite{BaudoinReber2026}.
By contrast, in the compact case, the spectrum is discrete and the corresponding representation is a series in Heckman--Opdam Jacobi polynomials \cite{RemlingRosler2011}.
Note that in the complex plane, the radial coordinate is simply the modulus of the Brownian motion, $\tau(t)= |Z(t)|$, and the radial process is a two-dimensional Bessel process.

\paragraph{The stochastic area process.}
The $d^c$-potential $\alpha=d^c \Phi$ is a primitive of the symplectic form $\omega$.
Stokes' theorem motivate the definition of the stochastic area as the Stratonovich line integral
\[
    S(t)=\int_{Z[0,t]}\alpha,
    \qquad\text{where}
    \qquad
    Z(0)=0.
\]
In the complex plane, this is L\'evy's stochastic area \cite{Levy1950}, namely the signed area enclosed between the Brownian path and its closing chord.
On a Hermitian symmetric space, the chord is replaced by the minimizing geodesic back to the starting point and $S$ corresponds to the integral of $\omega$ on some oriented filling of the loop.
This geometric construction is detailed at the beginning of Section~4.

\paragraph{The Jordan determinant winding process in tube domains.}
When the Jordan triple system is of tube type, i.e. when $b=0$, a holomorphic Jordan determinant $\det_{\mathcal J}$ is defined on $V$, with modulus
\[
    \mathcal J(z)=|\det_{\mathcal J}(z)|=\prod_{j=1}^r\lambda_j(z).
\]
On the complement of the complex hypersurface $\mathcal Z=\{\det_{\mathcal J}=0\}$, the closed form $\theta=2d^c\log\mathcal J=d\arg(\det_{\mathcal J})$ then defines, provided $Z(0)\notin \mathcal Z$, the winding process $A$ as the Stratonovich line integral
\[
    A(t)=\int_{Z[0,t]}\theta.
\]
This process records the winding of the Brownian path around the polar set $\mathcal Z$ in the chosen realization.
By contrast with the area, the winding depends on the choice of the chart since it fixes the spectral decomposition and hence the hypersurface $\mathcal{Z}$ too.
In the complex plane, the determinant is simply $z$, so that this definition recovers the usual winding angle around the origin studied by Spitzer and Yor \cite{Spitzer1958,Yor1980winding}.
The geometric interpretation in the tube-type case is discussed further at the beginning of Section~5.

\subsection*{Main results}

In the compact case, for both $S$ the stochastic area and $A$ the Jordan determinant winding process, we derive their conditional characteristic function in Theorems~\ref{characteristic function area} and~\ref{characteristic function dc log det}.
As for the flat and non-compact cases, the main ingredient of the proofs is a Yor transform \cite{Yor1980,Yor1980winding}:
changes of measure give exact conditional characteristic functions in terms of ratios of heat kernels with shifted multiplicities.

These formulas are placed alongside their flat and noncompact counterparts \cite{Levy1950,Yor1980winding,BaudoinReber2026} in the table below where $t>0$, $\alpha\in\mathbb R$, $\lambda=\tau(0)$ and $\mu=\tau(t)$.
We write $p_{t,\mathrm c}^{k}$ and $p_{t,\mathrm{nc}}^{k}$ respectively for the compact and noncompact heat kernels of $\frac12\mathcal L_k$, with the reference-measure normalization of \eqref{compact HO measure} and its hyperbolic counterpart in \cite{BaudoinReber2026}.
\begin{center}
\begingroup
\renewcommand{\arraystretch}{1.45}
\setlength{\tabcolsep}{5pt}
\begin{tabular}{l|c|l}
    Geometry & $F$ & Conditional characteristic function $\mathbb E(e^{i\alpha F(t)}\mid\tau(t)=\mu)$
    \\
    \hline
    Complex plane & $S$ & $
        |\alpha|t/[2\sinh(|\alpha|t/2)]\,
        \exp\!\left\{-\mu^2\bigl[(|\alpha|t/2)\coth(|\alpha|t/2)-1\bigr]/(2t)\right\}$ \\
    & $A$ & $
        \mathrm I_{|\alpha|}(\lambda\mu/t)/\mathrm I_0(\lambda\mu/t)$ 
        ($\mathrm I_s$ is the modified Bessel function of the first kind)\\
    \hline
    Compact & $S$ & $
        e^{-n|\alpha|t/2}
        \prod\nolimits_{j=1}^r(4\cos \lambda_j\cos \mu_j)^{|\alpha|/2}\,
        \bigl[p_{t,\mathrm c}^{a,1+|\alpha|,2b-|\alpha|}(\lambda,\mu)/p_{t,\mathrm c}^{a,1,2b}(\lambda,\mu)\bigr]$ \\
    & $A$ & $
        e^{-2|\alpha|(n+|\alpha|r)t}
        \prod\nolimits_{j=1}^r\bigl(\sin(2\lambda_j)\sin(2\mu_j)\bigr)^{|\alpha|}\,
        \bigl[p_{t,\mathrm c}^{a,1+2|\alpha|,0}(\lambda,\mu)/p_{t,\mathrm c}^{a,1,0}(\lambda,\mu)\bigr]$ \\
    \hline
    Noncompact & $S$ & $
        e^{n|\alpha|t/2}
        \prod\nolimits_{j=1}^r(4\cosh \lambda_j\cosh \mu_j)^{|\alpha|/2}\,
        \bigl[p_{t,\mathrm{nc}}^{a,1+|\alpha|,2b-|\alpha|}(\lambda,\mu)/p_{t,\mathrm{nc}}^{a,1,2b}(\lambda,\mu)\bigr]$ \\
    & $A$ & $
        e^{2|\alpha|(n+|\alpha|r)t}
        \prod\nolimits_{j=1}^r\bigl(\sinh(2\lambda_j)\sinh(2\mu_j)\bigr)^{|\alpha|}\,
        \bigl[p_{t,\mathrm{nc}}^{a,1+2|\alpha|,0}(\lambda,\mu)/p_{t,\mathrm{nc}}^{a,1,0}(\lambda,\mu)\bigr]$
\end{tabular}
\endgroup
\end{center}

For the compact case, the long-time behavior of $S$ and $A$ are proved in Theorem~\ref{Cauchy limit} and Corollary~\ref{Cauchy limit winding} from the characteristic functions, using convergence of the compact heat kernels to equilibrium uniformly in the shifted multiplicities. 
We summarize them, together with their flat and non-compact counterpart, in this second table below, where $\mathcal C_s$ denotes the centered Cauchy law with characteristic function $\xi\mapsto e^{-s|\xi|}$.
\begin{center}
\begingroup
\renewcommand{\arraystretch}{1.3}
\setlength{\tabcolsep}{7pt}
\begin{tabular}{l|c|c}
    Geometry & Stochastic area & Winding \\
    \hline
    Complex plane
        & $S^{\mathrm{flat}}(t)/t\overset{d}=S^{\mathrm{flat}}(1)$
        & $2A^{\mathrm{flat}}(t)/\log t\Longrightarrow\mathcal C_1$ \\
    Compact type
        & $S^{\mathrm c}(t)/t\Longrightarrow\mathcal C_{n/2}$
        & $A^{\mathrm c}(t)/t\Longrightarrow\mathcal C_{2n}$ \\
    Noncompact type
        & $S^{\mathrm{nc}}(t)/\sqrt t\Longrightarrow\mathcal N(0,r/4)$
        & $A^{\mathrm{nc}}(t)\Longrightarrow\mathcal C_{\log(1/\mathcal J(Z^{\mathrm{nc}}(0)))}$
\end{tabular}
\endgroup
\end{center}
The planar area identity holds for every $t>0$ by Brownian scaling while all other entries describe convergence in distribution as $t\to\infty$.
We refer to Spitzer's theorem \cite{Spitzer1958} for the planar winding limit and to \cite{BaudoinReber2026} for the noncompact limits.
Note that these asymptotic results allow one to distinguish two irreducible simply connected Hermitian Symmetric spaces of different type.
We give geometric interpretations of the differences with the non-compact case are proposed in the relevant sections.

\subsection*{Comparison with existing literature}

Stochastic areas and windings on complex projective spaces and compact Grassmannians were studied in \cite{BaudoinWang2017,BaudoinWang2021}---these are particular cases of our setting.
Their noncompact counterparts were treated in \cite{BaudoinWang2017,BaudoinDemniWang2023Stiefel}, while a general Jordan-theoretic treatment of the non-compact type, similar to the one of the present paper, was developed in \cite{BaudoinReber2026}.
Related geometric functionals have been studied beyond the Hermitian symmetric setting, on complex full flag manifolds \cite{BaudoinDemniKuijperWang2025}, complex partial flag manifolds with blocks of equal size \cite[Theorem~3.9 and Corollary~3.10]{Kuijper2025}, and quaternionic full flag manifolds \cite{BaudoinKuijperWang2026}.
For a fuller account of this background and its connections with stochastic analysis and geometry, the reader can refer to the introduction of \cite{BaudoinReber2026} and to the monograph \cite{BaudoinBook2024}. In the latter, connections with horizontal Brownian motion and hypoelliptic heat kernel are established.

\section{Preliminaries}

This first section gathers geometric foundations for the present discussion. In particular, it establishes the Jordan theoretic realization of an irreducible simply connected Hermitian Symmetric space of compact type and introduces its radial coordinates.

\subsection{K\"ahler manifolds}
\label{Preliminaries on complex geometry}

Throughout the paper, the conventions of \cite[Section~2]{BaudoinReber2026} are used.
Let $M$ be a complex manifold of complex dimension $n$, and consider local holomorphic coordinates $z_j=x_j+\ic y_j$.
We use the notation $
dz_j=dx_j+\ic dy_j$, $
d\bar z_j=dx_j-\ic dy_j
$, and
\[
\frac{\partial}{\partial z_j}
=
\frac12\left(
\frac{\partial}{\partial x_j}
-\ic\frac{\partial}{\partial y_j}
\right),
\qquad
\frac{\partial}{\partial \bar z_j}
=
\frac12\left(
\frac{\partial}{\partial x_j}
+\ic\frac{\partial}{\partial y_j}
\right).
\]
In these coordinates, the complex structure $J$ is the $(1,1)$--tensor characterized by
\[
J\frac{\partial}{\partial z_j}
=
\ic\frac{\partial}{\partial z_j},
\qquad
J\frac{\partial}{\partial \bar z_j}
=
-\ic\frac{\partial}{\partial \bar z_j}.
\]
Consider a Hermitian metric locally written as
\[
h=\sum_{i,j=1}^n h_{i\bar j}\,dz_i\otimes d\bar z_j
.
\]
The associated Riemannian metric $g$ and real two-form $\omega$ are respectively given by
$
g=\operatorname{Re}h
$
and
$
\omega=-\operatorname{Im}h
$.
The metric $h$ is K\"ahler when $d\omega=0$. This condition is equivalent to the identity $\nabla J=0$, where $\nabla$ is the Levi--Civita connection associated with $g$.
Throughout the paper, we use the convention
\[
\omega(u,v)=g(Ju,v),
\qquad
u,v\in T_xM.
\]
Denoting by $(h^{i\bar j})$ the inverse matrix of $(h_{i\bar j})$, the Laplace--Beltrami operator associated with $g$ is
\begin{align}
\label{fomula-laplacian}
\Delta
=
4\sum_{i,j=1}^n
h^{i\bar j}
\frac{\partial^2}{\partial \bar z_i\,\partial z_j}.
\end{align}
One of the characteristic features of the K\"ahler setting is that this expression contains no first-order term. This plays an important role when deriving a SDE for the Brownian motion in Section~\ref{sec:BM}.

The exterior derivative decomposes as $d=\partial+\bar\partial$, with
$
\partial^2=\bar\partial^2=0
$, $
\partial\bar\partial+\bar\partial\partial=0,
$
and the $d^c$ operator is defined by
\[
d^c
=
\frac{1}{2\ic}(\partial-\bar\partial).
\]
For any real-valued smooth function $f$, one then has
\begin{align}\label{dc formula}
d^cf
=
-\frac12\,df\circ J,
\qquad
(d^cf)^\sharp
=
\frac12 J\nabla f,
\end{align}
where $^{\sharp}$ stands for the musical isomorphism associated with $g$.

A smooth function $\Phi$ is called a K\"ahler potential if
\[
\omega=\ic\,\partial\bar\partial\Phi,
\qquad
\text{or equivalently},
\qquad
d(d^c\Phi)=\omega.
\]
Accordingly, $d^c\Phi$ is called the K\"ahler $d^c$--potential form associated with $\Phi$.
Such potentials are in general only locally defined, and the difference between two local potentials is the real part of a holomorphic function.

\subsection{The Jordan-theoretic realization of \texorpdfstring{$U/K$}{U/K}}
\label{subsec:compactifiction_HJT}


Let $U/K$ be an irreducible Hermitian symmetric space of compact type and rank $r$, and let $G/K$ denote its noncompact dual.
The Harish--Chandra realization identifies $G/K$ biholomorphically with a bounded symmetric domain $\Omega$ contained in a complex vector space $V$---see for example \cite{Helgason1978} or Part~III in \cite{Book_complexdomains}. Following \cite{Loos1977}, the latter is naturally endowed with the structure $(V,\{\})$ of a positive Hermitian positive Jordan Triple System (JTS)---we refer to \cite{Loos1977} and Part~V in \cite{Book_complexdomains} for details about them---defined by a triple product
\[
\{x\,y\,z\} \in V,
\qquad \forall x,y,z\in V
\]
which is $\mathbb{C}$--bilinear in $x$ and $z$, conjugate--linear in $y$, symmetric in $x$ and $z$, and satisfies the Jordan triple identity
\[
\{x\,y\,\{u\,v\,w\}\}
=
\{\{x\,y\,u\}\,v\,w\}
-
\{u\,\{y\,x\,v\}\,w\}
+
\{u\,v\,\{x\,y\,w\}\},
\qquad
\forall\, x,y,u,v,w \in V.
\]
Associated to the Jordan triple structure are the operators
\[
D(x,y)z := \{x\,y\,z\}, 
\qquad
Q(x)z := \frac{1}{2}\{x\,z\,x\}.
\]
The triple system is said to be positive when the \emph{canonical Hermitian trace form} on $V$ defined by the sesquilinear form
\begin{equation}\label{eq:trace-form}
(x|y) := \tr\bigl(D(x,y)\bigr),
\end{equation}
where $\tr$ denotes the ordinary trace of the endomorphism $D(x,y)\in \mathrm{End}_{\mathbb C}(V)$,
is positive definite.

The Bergman operator is defined for $x,y \in V$ by
\[
B(x,y) :=
\mathrm{Id} - D(x,y) + Q(x)Q(y).
\]
We now describe how the compactification of $(V,\{\})$ is usually defined following Chapter~7 in \cite{Loos1977}.
A pair $(x,y)\in V\times V$ is said to be quasi-invertible if and only if $\det B(x,y) \neq 0$ and the quasi-inverse of $(x,y)$, written $x^y$ is defined as $x^y:=B(x,y)^{-1}\left(x - Q(x)y\right)$.
One can then define an equivalence relation between pairs by 
\[
    (x,y) \sim (x',y') \Leftrightarrow 
        (x,y-y') \text{ quasi-invertible and } x'=x^{y-y'} 
    .
\]
Let $(x;y)$ denote the equivalence class of the couple $(x,y)$.
The compactification $\mathbf{X}$ of $V$ is then defined by $\mathbf{X}=(V\times V)/\sim$.

For every $a\in V$, let 
$
U_a:=\{(x;a):x\in V\}\subset \mathbf{X}
$
and consider the map
$$
\varphi_a:U_a\longrightarrow V,
\qquad
\varphi_a(x;a)=x.
$$

It follows from Proposition~7.7 and Theorem~7.10 in \cite{Loos1977} that the sets $(U_a)_{a\in V}$ form an open covering of $\mathbf{X}$ and endow it with the structure of a smooth projective variety. Each $U_a$ is an open dense affine subset of $\mathbf{X}$, and $\varphi_a$ is a biholomorphic chart. On the intersection $U_a\cap U_b$, the corresponding transition map is given by
$$
\varphi_a\circ\varphi_b^{-1}(x)=x^{\,b-a},
$$
whenever the pair $(x,b-a)$ is quasi-invertible. 


We next recall how this compactification is related to the compact symmetric space $U/K$. Consider the complex Lie group 
$
\mathbf G:=\operatorname{Aut}(\mathbf{X})^\circ
$
and let $P$ be the isotropy subgroup of
$
o:=(0;0)\in \mathbf{X}
$.
By Corollary~8.5 and Proposition~8.10 in \cite{Loos1977}, the group $\mathbf G$ acts transitively on $\mathbf{X}$, and the orbit map induces a biholomorphism
$$
\mathbf G/P\simeq \mathbf{X}.
$$
Considering two different complex conjugation of $\mathbf{G}$, one obtains the real forms $G$---i.e. the Lie group used in the definition of the noncompact dual $G/K$---and $G_c$ whose Lie algebras have Cartan decomposition
$$
\operatorname{Lie}(G)=\mathfrak k\oplus\mathfrak p,
\qquad \text{and} \qquad
\operatorname{Lie}(G_c)
=
\mathfrak k\oplus i\mathfrak p.
$$
By Proposition~9.9 in \cite{Loos1977}, the group $G_c$ acts transitively on $\mathbf{X}$ and its isotropy subgroup at $o$ is $K$. Consequently, the orbit map
$
G_c/K \ni gK\longmapsto g\cdot o \in \mathbf{X},
$
is a biholomorphism. Since $G_c/K$ is the compact dual of $G/K$, we identify $G_c$ with $U$ and henceforth identify
$
\mathbf{X}\simeq U/K
$.
In particular, the canonical embedding
$
V \ni x\longmapsto(x;0) \in \mathbf{X},
$
identifies $V$ with the affine big cell $U_0$ of $U/K$. We thus have
$$
G/K
\simeq
\Omega
\subset
V
\simeq
U_0
\subset
\mathbf{X}
\simeq
U/K.
$$

We now describe the metric associated with the choice $V \simeq U_0$. First, let the \emph{compact Bergman operator} be defined by
$$
B_c(x,y)
:=
B(x,-y)
=
\mathrm{Id}+D(x,y)+Q(x)Q(y),
\qquad x,y\in V.
$$
The compact generic norm $N_c$ is the polynomial normalized by $N_c(0,0)=1$ and characterized by
$$
N_c(x,y)^\gamma
=
\det B_c(x,y),
$$
where $\gamma$ is a constant called the genus of the Jordan triple system.

For $z \in U_0\simeq V$, the operator $B_c(z,z)$ is Hermitian and positive definite with respect to the trace form \eqref{eq:trace-form}. The corresponding \emph{genus-normalized compact Bergman Hermitian metric} can be written intrinsically in the chart $U_0$, identifying the tangent bundle $TX$ with copies of $V$, as
\begin{equation}\label{eq:bergman-metric-jordan}
h_z(u,v)=
\frac{1}{\gamma}
\bigl(B_c(z,z)^{-1}u \,\big|\, v\bigr),
\qquad 
u,v\in V\simeq T^{1,0}_z V.
\end{equation}
Here $h_z$ is viewed as a sesquilinear form on $T^{1,0}_zV \times T^{1,0}_zV$.
The metric $h$ is K\"ahler and coincides at $z=0$ with $\gamma^{-1}$ times the Hermitian trace form. In fact it is entirely determined by this last fact together with the $K$-invariance of the trace form and the $U$-invariance of the metric using the same arguments as in \cite[2.10]{Loos1977}.

If $dz$ denotes the Lebesgue measure on $U_0\simeq V\simeq\mathbb C^n$, then the Riemannian volume measure associated with the Bergman metric is, up to a positive multiplicative constant,
\begin{equation}\label{eq:volume-detB}
d\mu_c(z) = N_c(z,z)^{-\gamma}\, dz.
\end{equation}
The associated $U$--invariant K\"ahler form is given on $U_0$ by
\[
\omega = \frac{i}{2\gamma} \partial \bar{\partial} \log \mathrm{det} B_c(z,z),
\]
so that a K\"ahler potential on the chart $U_0$ is
\[
\Phi(z) 
= \frac{1}{2} \log N_c(z,z)
= \frac{1}{2\gamma}\log \det B_c(z,z).
\]

\subsection{Polar decomposition in Hermitian Jordan Triple Systems}
\label{premilimnaries polar decomposition}

A fundamental tool associated to a Jordan triple system is the notion of a \emph{Jordan frame}, which yields a spectral (polar) decomposition in $V$.

An element $e\in V$ is called a \emph{tripotent} if $\{e,e,e\}=2e$. For every tripotent $e$, the space $V$ admits the $(\cdot|\cdot)$--orthogonal Peirce decomposition
\[
V=V_0(e)\oplus V_1(e)\oplus V_2(e),
\]
where
\[
V_j(e)=\{\, v \in V : D(e,e)v= j v\,\}, 
\qquad j=0,1,2.
\]
A tripotent $e$ is said to be \emph{primitive} if $\dim V_2(e)=1$, equivalently $V_2(e)=\mathbb{C}e$. Two tripotents $e,f$ are \emph{orthogonal} if $D(e,f)=0$, so that $e,f$ are $(\cdot\mid\cdot)$-orthogonal.

A \emph{Jordan frame} is a maximal family
$
(e_1,\dots,e_r)
$
of pairwise orthogonal primitive tripotents. The integer $r$ is called the rank of $V$. 
Relative to a Jordan frame, one has the joint Peirce decomposition
\[
V=\bigoplus_{0\le i\le j\le r} V_{ij},
\]
where $V_{00}=0$ and
\[
V_{ij}
=
\left\{ 
v \in V : 
D(e_k,e_k)v= (\delta_{ik}+\delta_{jk}) v,
\ \forall k=1,\dots,r
\right\}.
\]
This decomposition is orthogonal with respect to the canonical Hermitian form.

There exist integers $a,b\in\mathbb{N}$, called the \emph{characteristic multiplicities}, independent of the choice of Jordan frame, such that
\[
\dim V_{ij} = a \quad (1 \le i < j \le r), 
\qquad 
\dim V_{0i} = b \quad (1 \le i  \le r), 
\qquad 
\dim V_{ii} = 1 \quad (1 \le i  \le r).
\]
The triple $(r,a,b)$ characterizes $V$ and the associated Hermitian symmetric spaces. It satisfies
\begin{align}\label{dimension}
n=\dim V = r + \frac{r(r-1)}{2}a + rb, 
\qquad 
\gamma=(r-1)a+b+2.
\end{align}

More precisely, for every $z\in V$ there exist $k\in K$ and uniquely determined real numbers
\[
\infty > \lambda_1 \ge \lambda_2 \ge \cdots \ge \lambda_r \ge 0
\]
such that
\begin{align}\label{polar decomposition}
z = k\cdot \left(\sum_{j=1}^r \lambda_j e_j\right).
\end{align}
The numbers $\lambda_j$ are called the \emph{spectral values} of $z$.

\begin{remark}
    For the realization as a bounded symmetric domain $\Omega\subset V$ of the noncompact dual $G/K$ of $U/K$ obtained by the Harish-Chandra embedding, the above result provides uniquely determined spectral values for any $z\in G/K$.
    In contrast, for $U/K$, one obtains the decomposition and the unicity for $z\in U_b\subset U/K$ only once an appropriate chart $U_b \simeq V$ for some $b\in V$ is chosen, the choice of the latter being arbitrary.
\end{remark}

From the generic norm $N_c$, one can define the generic minimal polynomial as a function of $T$ by
\[
    m(T,x,y) = T^r N_c(T^{-1}x,-y).
\]
It is known \cite[(4.15), proof of (4.16)]{Loos1977} that its coefficients are polynomial functions of $(x_i,\bar{y}_j:1 \le i,j\le n)$ and that the squared spectral values $\lambda_i^2$ of $z\in V$ are the roots of $m(T,z,z)$. As a consequence the spectral values are continuous functions of $z$---we refer to \cite[(9.17.4)]{dieudonne1960foundations}.

The \emph{regular set} of $V$ is defined as
\[
\mathrm{reg} (V):=\left\{  z \in V :  \lambda_1(z) > \cdots > \lambda_r(z) >0 \right\}.
\]
It is open since the spectral values are continuous functions of $z$. Moreover $\mathrm{reg} (V)$ is dense in $V$ because of the linearity of $(\lambda_{i})_{1 \le i \le r} \mapsto \sum_{j=1}^r \lambda_j e_j$ and the fact that $K$ acts linearly on $V$.
Since the discriminant polynomial $\Delta$ of the generic minimal polynomial is different from zero on $\mathrm{reg}(V)$, applying the implicit function theorem to $m(s,z,z)=0$ yields the smoothness of $\lambda: z \to (\lambda_1(z),\cdots,\lambda_r(z))$ on $\mathrm{reg}(V)$.

By $K$--invariance of the trace form one has
\[
(z|z) = \gamma \sum_{j=1}^r \lambda_j^2.
\]

For $e=\sum_{i=1}^r\lambda_ie_i$, the compact Bergman operator preserves each Peirce space and acts by scalar multiplication:
\begin{align}
B_c(e,e)|_{V_{ij}} &= (1+\lambda_{i}^{2})(1+\lambda_{j}^{2})\,\mathrm{Id} \quad (i<j), \nonumber \\
B_c(e,e)|_{V_{i0}} &= (1+\lambda_{i}^{2})\,\mathrm{Id}, \nonumber \\
B_c(e,e)|_{V_{ii}} &= (1+\lambda_{i}^{2})^{2}\,\mathrm{Id}. \label{action bergman}
\end{align}
Eventually, these expressions define $B_c(z,z)$ for any $z \in V$ written in polar form $z = k\cdot \sum_{i=1}^r \lambda_i e_i$ through the relation
\[
    B_c(k\cdot z, k \cdot z)= k\, B_c(z,z) \,k^{-1}
    ,
    \qquad \forall k\in K
    .
\]
Thus $B_c(z,z)$ is block--diagonal with respect to the Peirce decomposition, and
\[
N_c(z,z)=\prod_{j=1}^r (1+\lambda_j^2).
\]

Finally, from Formula 1.11 in \cite{Faraut-Koranyi} the volume measure \eqref{eq:volume-detB} admits, the following polar integration formula:
\begin{align}\label{Polar integration}
\int_{U_0}f(z) \, d\mu(z)
=
c_V 
\int_K 
\int_{\mathbb{R}_{\ge0}^r} 
f\!\left(k \cdot \sum_{j=1}^r \sqrt{x_j}\, e_j\right)
\, d\hat\nu_{\gamma,a,b}(x)\, dk,
\end{align}
where $dk$ is the normalized Haar measure on $K$, and $\hat\nu_{\gamma,a,b}$ is the \emph{Selberg measure} on $\mathbb{R}^r$ given by
\begin{align}\label{selberg measure}
d\hat\nu_{\gamma,a,b} (x)
=
\prod_{j=1}^r (1+x_j)^{-\gamma}
\prod_{j=1}^r x_j^b
\prod_{1 \le i < j \le r} |x_i-x_j|^a
\; dx_1\cdots dx_r.
\end{align}
Note that, from the polar integration formula, $\mathrm{reg}(V)$ is a full measure subset of $V$, since the sets of  the form $\{\lambda_i=\lambda_j\}$ and $\{\lambda_i=0 \}$ are contained in hyperplanes of $\mathbb{R}^r$.
The constant $c_\Omega$ is
\[
c_V
=
\pi^n 
\frac{\Gamma\!\left( \frac{a}{2}+1\right)^r}
{\Gamma_V\!\left( \frac{ra}{2}+1\right)
 \Gamma_V\!\left( \frac{n}{r}\right)},
\qquad
\text{where}
\qquad
\Gamma_V (\nu)
:=
\prod_{j=1}^r 
\Gamma \left( \nu-\frac{j-1}{2}a\right)
\]
is the \emph{Gindikin--Koecher Gamma function}.

\section{Brownian motion in Jordan-theoretic realization}
\label{sec:BM}

In this section, we study Brownian motion on Hermitian symmetric spaces of compact type in the coordinates provided by their Jordan-theoretic realization. We derive the dynamics of its spectral values and identify the associated radial diffusion. 

\subsection{Brownian motion in \texorpdfstring{$\mathbf{X}$}{\mathbf{X}}}
\label{subsec:BM in X}

Since the \emph{genus-normalized compact Bergman Hermitian metric} $h$ is $U$-invariant, the Laplace-Beltrami operator $\Delta$ associated with the riemannian metric $g=\mathrm{Re}(h)$ is $U$-equivariant while $h$ is given in local coordinates on the chart $U_0$ by \cref{eq:bergman-metric-jordan}.
As the action of $U$ on $U/K$ is transitive, this prompts us to introduce the atlas made of the charts $(u \cdot U_0,\psi_u)$ for $u\in U$ where $\psi_u=\varphi_0(u^{-1}\cdot)$. On the chart $u \cdot U_0$, for $z\in u \cdot U_0$ and $v,w\in V\simeq T^{1,0}_z\Omega$, we have
\[
    h_z(v,w)
    =
    (u^*
    h)_{u^{-1}\cdot z}(v,w)
    =
    h_{u^{-1}\cdot z}(v,w)
    =
    \frac{1}{\gamma}
    \bigl(B_c(u^{-1}\cdot z,u^{-1}\cdot z)^{-1}v \,\big|\, w\bigr).
\]
In this subsection, we show that a Brownian motion on $U/K$ started in some chart $u\cdot U_0$ never leaves it almost surely and derive the stochastic differential equation describing its dynamics.

\begin{lemma}\label{codim complement big cell}
For every $a\in V$, the complement $\mathbf{X}\setminus U_a$ is a finite
union of smooth locally closed real submanifolds of $\mathbf{X}$, each of real
codimension at least $2$.
\end{lemma}

\begin{proof}
Let $b\in V$. A point $(x;b)\in U_b$ belongs to $U_a$ if and
only if the pair $(x,b-a)$ is quasi-invertible. By
\cite[(7.4)]{Loos1977}, this is equivalent to
\[
    \delta(x,b-a)=\det B(x,b-a)\neq0.
\]
Consequently,
\[
    \varphi_b\bigl((\mathbf{X}\setminus U_a)\cap U_b\bigr)
    =
    \{x\in\mathbb C^n:\delta(x,b-a)=0\}.
\]
The map
$
    x\longmapsto\delta(x,b-a)
$
is a holomorphic polynomial which is not identically zero since
$
    \delta(0,b-a)=1.
$
Its zero set is therefore either empty or a complex algebraic subset
of $\mathbb C^n$ of complex dimension at most $n-1$. Viewing
$\mathbb C^n$ as $\mathbb R^{2n}$, it is a real algebraic set of real
dimension at most $2n-2$.

By Whitney's theorem \cite[Theorem~2]{Whitney1957}, this zero set is
a finite union of smooth locally closed real submanifolds of
$\mathbb R^{2n}$, each of real codimension at least $2$. Since
$\varphi_b$ is a diffeomorphism and $U_b$ is open in $\mathbf{X}$, their
inverse images under $\varphi_b$ are smooth locally closed real
submanifolds of $\mathbf{X}$ of the same codimension.

Finally, $\mathbf{X}\setminus U_a$ is compact, being closed in the compact
manifold $\mathbf{X}$. It can therefore be covered by finitely many charts
$U_{b_1},\ldots,U_{b_m}$. Applying the preceding decomposition in
each of these charts shows that $\mathbf{X}\setminus U_a$ is a finite union of
smooth locally closed real submanifolds of real codimension at least
$2$.
\end{proof}

\begin{corollary}
    \label{cor:polar_complement_big_cell}
    The set $\mathbf{X}\setminus U_0$ is a polar set for the Brownian motion on $\mathbf{X}$.
\end{corollary}

\begin{proof}
By Lemma~\ref{codim complement big cell}, $\mathbf{X}\setminus U_0$ is a finite union of smooth locally closed submanifolds of real codimension at least $2$.
Let $d$ denote the real dimension of $\mathbf{X}$.
Each one of these submanifolds can be covered by countably many compact sets $K$ contained in coordinate charts, and their images in $\mathbb{R}^d$ by the charts have finite $(d-2)$-dimensional Hausdorff measure.

When $d\ge3$, these images have zero Newtonian capacity by Theorem~4.27 in \cite{MortersPeres2010}. Standard localization, the Poincaré inequality on bounded coordinate domains, and local comparison with the Euclidean energy then imply $\operatorname{Cap}_1(K)=0$. When $d=2$, the compact sets $K$ are finite sets of points, and the usual logarithmic cut-off argument gives the same conclusion.

As a consequence, by countable subadditivity of $\operatorname{Cap}$, this yields $\operatorname{Cap}_1(\mathbf{X}\setminus U_0)=0$. Finally, since Brownian motion has a transition density with respect to the Riemannian volume measure $\mu_c$, the usual polarity criterion applies---we refer to Theorems 4.1.2, 4.2.1 and 4.2.4 in \cite{FukushimaOshimaTakeda2010}.
\end{proof}

It is therefore enough to study the Brownian motion started at $z\in U/K$ in any chart $u \cdot U_0$ that contains it.

\begin{theorem}\label{Theorem EDS}
Let $u\in U$ and let $(Z(t))_{t \ge 0}$ be a Brownian motion on $U/K$ started from $z\in u\cdot U_0$. Almost surely, $Z(t)$ belongs to $u\cdot U_0$ for every $t\ge0$, and its coordinate process $Z_0(t)=\psi_u(Z(t))$ is the unique strong solution to the stochastic differential equation
\begin{align}\label{EDSbrown}
    dZ_0(t)=
    \sqrt{\gamma}B_c(Z_0(t),Z_0(t))^{1/2}\,d\beta(t),
    \qquad
    Z_0(0)=\psi_u(z),
\end{align}
where $(\beta(t))_{t \ge 0}$ is a complex Brownian motion on $\left(V,\bigl(\cdot\mid\cdot\bigr)\right)$, in the sense that
$\beta(t)=\sum_{j=1}^n\beta_j(t)\mathrm{f}_j$,
where $(\mathrm{f}_j)_{1\le j\le n}$ is an orthonormal basis of $\left(V,\bigl(\cdot\mid\cdot\bigr)\right)$ and
$\beta_j=B_j^1+iB_j^2$ for independent standard real Brownian motions $B_j^1,B_j^2$.
\end{theorem}

\begin{proof}
Since $u$ is an isometry, $u^{-1}\cdot Z(t)$ is also a Brownian motion on $\mathbf{X}$ and its starting point $u^{-1}\cdot z$ belongs to $U_0$. As a consequence, it suffices to study the Brownian motion started at $x=\psi_u(z)\in V\cong U_0$.

Note that $z\mapsto B_c(z,z)^{1/2}$ is locally Lipschitz since (1) $B_c(z,z)$ can be written in any basis as a matrix whose entries are polynomials in the variables $(z_i,\bar z_j:1\le i,j\le n)$ and (2) the eigenvalues of $B_c(z,z)$ are positive---it can be seen from the diagonalization exposed earlier of $B_c$ in a Peirce decomposition. As a consequence, there exists a unique strong solution $Z_0(t),t\ge0$ to \cref{EDSbrown} started at $Z_0(0)=x$ up to some explosion time $\xi$.

A direct computation then shows that the diffusion $Z_0(t),t\ge0$ has generator $\frac12\Delta$, where $\Delta$ is the Laplace-Beltrami operator of the compact Bergman metric. Thus, $Z_0(t),t\ge0$ is a Brownian motion on the time interval $[0,\xi)$.
Moreover, $\mathbf{X}$ is compact and $V\cong U_0$ is an open dense subset of $\mathbf{X}$, so that $\xi$ is the hitting time of $\mathbf{X}\setminus U_0$.

By Corollary~\ref{cor:polar_complement_big_cell}, $\mathbf{X}\setminus U_0$ is a polar set for the Brownian motion. Therefore, $\xi=+\infty$ almost surely, and $Z_0(t),t\ge0$ is a Brownian motion in $\mathbf{X}$ started at $x\in U_0\cong V$ which never leaves $U_0$. Finally, identifying $U_0$ with $V$, $Z(t)=u\cdot Z_0(t),t\ge0$ is the Brownian motion started at $z\in u\cdot U_0$ and almost surely it never exits $u\cdot U_0$.
\end{proof}

\begin{remark}
    An important consequence of the previous result is that, when studying $U$-invariant quantities of the the Brownian motion on $U/K$, one can always, without loss of generality, assume that the process is started from $o=eK$. Moreover, the Brownian motion never leaves the $U_0$. That is, seen in the chart centered at $o$, we're left dealing with a process on $V$ started at the origin $0$.
\end{remark}

\subsection{Spectral values of the Brownian motion}
\label{spectral values diffusion}

We now introduce the radial compact Heckman--Opdam Laplacian of type
$BC_r$, its associated diffusion process and its heat kernel, following
\cite{RemlingRosler2011} and \cite{demni2009beta}. We will show in the next
theorem that, if $(\lambda_i(t))_{1\le i\le r}$ are the spectral values of the
Brownian motion written in one of the charts introduced above, then the
process defined by $\tau_i(t)=\arctan(\lambda_i(t))$ is a compact
Heckman--Opdam process whose generator is determined by the characteristic
multiplicities $a$ and $b$.

To this end, introduce the sets
\[
\mathcal C
=
\left\{
    \tau\in\mathbb R^r:
    0<\tau_r<\cdots<\tau_1<\frac{\pi}{2}
\right\},
\qquad
\bar{\mathcal C}
=
\left\{
    \tau\in\mathbb R^r:
    0\le\tau_r\le\cdots\le\tau_1\le\frac{\pi}{2}
\right\},
\]
and consider on $\mathcal C$ the diffusion operator
\begin{equation}
\label{radial generator}
\begin{aligned}
\mathcal L_{k_1,k_2,k_3}
=
\sum_{i=1}^r\frac{\partial^2}{\partial\tau_i^2}
+\sum_{i=1}^r
\Bigg(&
    k_3\cot(\tau_i)
    +2k_2\cot(2\tau_i)
    \\
    &+k_1\sum_{j\ne i}
    \bigl(
        \cot(\tau_i-\tau_j)
        +\cot(\tau_i+\tau_j)
    \bigr)
\Bigg)
\frac{\partial}{\partial\tau_i}.
\end{aligned}
\end{equation}
When no confusion is possible, we write $k$ for the triple
$(k_1,k_2,k_3)$. The measure
\begin{align}
\label{compact HO measure}
dm_k(\tau)
={}&
\prod_{i=1}^r
|\sin\tau_i|^{k_3}|\sin(2\tau_i)|^{k_2}
\nonumber\\
&\times
\prod_{1\le i<j\le r}
\left|
    \sin(\tau_i-\tau_j)\sin(\tau_i+\tau_j)
\right|^{k_1}
\,d\tau
\end{align}
is invariant and symmetrizing for $\mathcal L_k$.

Throughout the paper, we consider $k_1\ge1$, $k_2\ge1$ and
$k_2+k_3\ge1$. Under these assumptions, the stochastic differential
equation associated with $\frac12\mathcal L_k$ admits a unique strong
solution for every initial condition in $\bar{\mathcal C}$ and, almost
surely, this solution belongs to $\mathcal C$ for every $t>0$. Indeed,
$k_1\ge1$ prevents collisions between the particles, while
$k_2+k_3\ge1$ and $k_2\ge1$ prevent the process from reaching respectively
the walls $\tau_r=0$ and $\tau_1=\pi/2$---we refer to
\cite[Corollary~6.7]{Graczyk_Malecki_2014} and to the discussion following
Proposition~3.1 in \cite{demni2009beta}.

We next introduce the notation needed to describe the heat kernel. Let
$(e_1,\ldots,e_r)$ be the canonical basis of
$\mathbb R^r$ and consider the positive root system
\[
\mathcal R_+
=
\left\{
    2e_i,4e_i:1\le i\le r
\right\}
\cup
\left\{
    2e_p\pm2e_q:1\le p<q\le r
\right\}.
\]
We write $\mathcal R=\mathcal R_+\cup(-\mathcal R_+)$. The multiplicity
function associated with $k$ is given by
$k_{2e_i}=k_3/2$, $k_{4e_i}=k_2/2$ and
$k_{2e_i\pm2e_j}=k_1/2$. With this convention,
\eqref{radial generator} is the compact Heckman--Opdam Laplacian associated
with $\mathcal R_+$ and the multiplicity function $k$.

For $\alpha\in\mathcal R$, write
$\alpha^\vee=2\alpha/\langle\alpha,\alpha\rangle$ for its coroot, and let
$Q^\vee$ be the lattice generated by the coroots. The reflections
$s_\alpha(x)=x-\langle\alpha^\vee,x\rangle\alpha$ generate the Weyl group
$W$, while $W_{\mathrm{aff}}=2\pi Q^\vee\rtimes W$ denotes the affine Weyl
group. Its action on $\mathbb R^r$ is given by
$(2\pi q^\vee,w)\cdot x=w\cdot x+2\pi q^\vee$, and
$\bar{\mathcal C}$ is a fundamental alcove for this action.

The lattice of (dominant) weights $\Lambda$ ($\Lambda^+$) are defined by
\begin{align*}
    \Lambda &=
        \left\{
            \lambda\in\mathbb{R}^r
            :
            2 \lambda_\alpha \in \mathbb{Z}, \forall \alpha\in \mathcal{R}
        \right\}
        =
        2\mathbb Z^r
        ,
\end{align*}
where 
$\lambda_\alpha = \langle \lambda, |\alpha|^{-2}\alpha\rangle$
, and
\begin{align*}
    \Lambda^+ &=
        \left\{
            \lambda\in\mathbb{R}^r
            :
            2 \lambda_\alpha \in \mathbb{Z}^+, \forall \alpha\in \mathcal{R}_+
        \right\}
        \\
        &=
        2\{(n_1,\ldots,n_r)\in\mathbb Z^r:
n_1\ge\cdots\ge n_r\ge0\}
    .
\end{align*}
In particular, for every
$\lambda\in\Lambda$ and $\alpha^\vee\in Q^\vee$ for some $\alpha\in\mathcal{R}$,
$e^{\ic\langle\lambda,x+2\pi \alpha^\vee\rangle}
=e^{\ic\langle\lambda,x\rangle}$.

Assume first that $k_3\ge0$. For $\lambda\in\Lambda^+$, let
$R_\lambda^k$ denote the normalized Heckman-Opdam Jacobi polynomial
associated with $\mathcal R$ and $k$ as defined in \cite{RemlingRosler2011}. It is $W_{\mathrm{aff}}$--invariant,
satisfies $R_\lambda^k(0)=1$, and
\[
\mathcal L_kR_\lambda^k
=
-\theta_\lambda(k)R_\lambda^k,
\qquad
\theta_\lambda(k)
:=
\langle\lambda,\lambda+2\rho(k)\rangle,
\]
where $\rho(k)=\frac12\sum_{\alpha\in\mathcal R_+}k_\alpha\alpha$.
The family $(R_\lambda^k)_{\lambda\in\Lambda^+}$ is an orthogonal basis of
$L^2(\bar{\mathcal C},m_k)$. Writing
$r_\lambda(k)=\|R_\lambda^k\|_{L^2(\bar{\mathcal C},m_k)}^{-2}$, the heat
kernel of $\frac12\mathcal L_k$ with respect to $m_k$ is given by
\begin{equation}
\label{compact heat kernel expansion}
p_t^k(x,y)
=
\sum_{\lambda\in\Lambda^+}
r_\lambda(k)e^{-\theta_\lambda(k)t/2}
R_\lambda^k(x)R_\lambda^k(-y).
\end{equation}
The series converges absolutely and uniformly on
$\bar{\mathcal C}\times\bar{\mathcal C}$ for every $t>0$---see
\cite[Proposition~3.4]{RemlingRosler2011}.

For completeness, we recall the explicit expression of $r_\lambda(k)$ that
will be used later. With the normalization \eqref{compact HO measure}
one
has
\begin{align}
\label{norm compact Jacobi polynomial}
r_\lambda(k)
=
\frac{1}{m_k(\overline{\mathcal{C}})}
\prod_{\alpha\in\mathcal R_+}
\frac{f_\alpha^k(2 \lambda_\alpha)}{f_\alpha^k(0)},
\end{align}
where $\lambda_\alpha=\langle\lambda,\alpha^\vee\rangle/2$,
$\rho_\alpha(k)=\langle\rho(k),\alpha^\vee\rangle/2$, and, writing $k_{\alpha/2}=0$ when $\alpha/2\notin\mathcal R$,
\[
f_\alpha^k(s)
=
\frac{
    \Gamma\!\left(
        s+2\rho_\alpha(k)+\frac12k_{\alpha/2}+k_\alpha
    \right)
    \Gamma\!\left(
        s+2\rho_\alpha(k)-\frac12k_{\alpha/2}+1
    \right)
}{
    \Gamma\!\left(
        s+2\rho_\alpha(k)+\frac12k_{\alpha/2}
    \right)
    \Gamma\!\left(
        s+2\rho_\alpha(k)-\frac12k_{\alpha/2}-k_\alpha+1
    \right)
}.
\]

We finally explain how the case $k_3<0$ can be reduced to the preceding
one. Following \cite{demni2009beta}, let $T(k_1,k_2,k_3)=(k_1,k_2+k_3,-k_3)$ and define the involution
$\iota:\bar{\mathcal C}\to\bar{\mathcal C}$ by
$\iota(\tau_1,\ldots,\tau_r)
=(\pi/2-\tau_r,\ldots,\pi/2-\tau_1)$.
A direct computation gives
$\mathcal L_k(f\circ\iota)=(\mathcal L_{T(k)}f)\circ\iota$ and
$\iota_\#m_k=2^{-rk_3}m_{T(k)}$. Consequently, we have
\begin{equation}
\label{reflection compact heat kernel}
p_t^k(x,y)
=
2^{rk_3}p_t^{T(k)}(\iota(x),\iota(y)).
\end{equation}
If $k_3<0$, the multiplicities associated with $T(k)$ are nonnegative under our assumptions.
Moreover, a direct computation yields $\rho(T(k))=\rho(k)$, and therefore
\[
p_t^k(x,y)
=
2^{rk_3}
\sum_{\lambda\in\Lambda^+}
r_\lambda(T(k))e^{-\theta_\lambda(k)t/2}
R_\lambda^{T(k)}(\iota(x))
R_\lambda^{T(k)}(-\iota(y)).
\]

\begin{remark}
The series representation 
above
is the compact counterpart of the integral heat-kernel representation used in \cite{BaudoinReber2026}. 
In the noncompact setting, the radial Laplacian involves $\coth$ instead of $\cot$, and its spectrum is continuous---when considering nonnegative root multiplicities. 
Its spectral decomposition is then expressed in terms of the Heckman--Opdam hypergeometric functions of which the Jacobi polynomials we use are a specialization \cite[Lemma~2.6]{RemlingRosler2011}.

\end{remark}

For $u\in U$, let $(u\cdot U_0,\psi_u)$ be one of the charts introduced in Subsection~\ref{subsec:BM in X}. From Corollary~\ref{cor:polar_complement_big_cell} and the $U$--invariance of the Brownian motion, a Brownian motion started from $z\in u\cdot U_0$ almost surely never leaves $u\cdot U_0$. We can therefore define its coordinates in this chart by
\[
Z_u(t)=\psi_u(Z(t)), \qquad t\geq0.
\]

\begin{theorem}\label{spectral diffusion compact}
Let $(Z(t))_{t\geq0}$ be a Brownian motion on $\mathbf{X}$ started from $z\in u\cdot U_0$ for some $u\in U$, and let $\lambda_i(t)$, $1\leq i\leq r$, be the spectral values of $Z_u(t)$. Then, for every $t>0$,
$
\mathbb P\bigl(Z_u(t)\in\mathrm{reg}(V)\bigr)=1,
$
and the process
\[
\tau(t)=\bigl(\arctan(\lambda_1(t)),\ldots,\arctan(\lambda_r(t))\bigr),\qquad t\geq0,
\]
is a diffusion process with generator $\frac12\mathcal L_{a,1,2b}$, a semimartingale, and the unique strong solution of the stochastic differential equation
\begin{align}\label{SDE tau}
d\tau_i(t)
=
d\beta_i(t)
+
\left(
b\cot(\tau_i(t))
+\cot(2\tau_i(t))
+\frac a2\sum_{j\neq i}
\bigl(\cot(\tau_i(t)-\tau_j(t))+\cot(\tau_i(t)+\tau_j(t))\bigr)
\right)dt,
\end{align}
where $\beta(t)$ is a Brownian motion in $\mathbb R^r$ and
$
\tau_i(0)=\arctan\bigl(\lambda_i(\psi_u(z))\bigr)$, $1\leq i\leq r
$.
In particular, when $z=uK$, we have $Z_u(0)=0$ and $\tau(0)=0$.
\end{theorem}


\begin{proof}
By $U$--invariance and Theorem~\ref{Theorem EDS}, it is enough to work
with the coordinate process $Z_u(t)$ in $V$.
Indeed, it has already been shown that $\mathbf{X} \setminus \left( u\cdot U_0\right)$ is polar for the Brownian motion started at $z\in u\cdot U_0$. The argument in the proof of Theorem~3 in \cite{BaudoinReber2026}---relying on Lemma~2 therein---can then be reused with $B$ replaced by $B_c$.

First, assume that $Z_u(0)\in\mathrm{reg}(V)$, and let $S$ be $Z_u$'s first exit time from $\mathrm{reg}(V)$. 
Steps~1 and~2 in \cite{BaudoinReber2026} carry over with $B$ replaced by $B_c$ and $\arctanh$ by $\arctan$, using the compact polar integration formula \eqref{Polar integration} in Step~2. Thus, up to time $S$, the process $\tau_i(t)=\arctan(\lambda_i(t))$ is a diffusion with generator $\frac12\mathcal L_{a,1,2b}$ and it satisfies \eqref{SDE tau}. Note that $S$ is also the first exit time of $\tau$ from $\mathcal{C}$. 

To prove that walls of the alcove $\mathcal{C}$ are not attained, the argument differs from the one in \cite{BaudoinReber2026}.
In the notation of \cite{demni2009beta}, writing $x_i=\sin^2\tau_i$, \eqref{SDE tau} corresponds the SDE of a $\beta$-Jacobi process whose parameters are
\[
\beta=a,\qquad
p=r-1+\frac{2(b+1)}a,\qquad
q=r-1+\frac2a.
\]
Since $b\ge0$, we have
\[
\min( p, q)
=r-1+\frac2a
>r-1+\frac1a.
\]
As a consequence, \cite[Corollary~2.1]{demni2009beta} gives global strong existence and uniqueness of the solution to \eqref{SDE tau}. Moreover, by \cite[Corollary~6.7]{Graczyk_Malecki_2014}, the particles do not collide since $a\ge1$, that is, the walls $\tau_i=\tau_{i+1}$ are not reached a.s.
Finally, the remark following Proposition~3.1 in \cite{demni2009beta}
ensures that neither endpoint wall $\tau_r=0$ nor
$\tau_1=\pi/2$ is reached a.s.
Thus, a solution started in $\mathcal C$ never leave this set a.s.
By local uniqueness, it agrees with $\tau$ up to $S$, and therefore $S=+\infty$ almost surely.

Finally, for an arbitrary initial point, the heat-kernel and Markov argument of Step~4 in \cite{BaudoinReber2026} applies with $\Omega$ replaced by $V$. Indeed, the nonregular set has zero Riemannian volume, so $Z_u(1/m)\in\mathrm{reg}(V)$ almost surely for every $m\ge1$. Applying the preceding non-attainment argument after each time $1/m$ shows that, by continuity of the paths, $Z_u(t)\in\mathrm{reg}(V)$ for every $t>0$ a.s. 
To conclude, note that by \cite[Corollary~2.1]{demni2009beta}, the compact radial SDE \eqref{SDE tau} admits a unique global strong solution also from any arbitrary initial point. 
By the Feller property of its semigroup (see \cite[Theorem~3.9]{RemlingRosler2011}), letting $m\to\infty$ in the finite-dimensional distributions of $(\tau(t+1/m))_{t\ge0}$ extends the identification in law to the starting point.
In particular, the drift is integrable near zero, so that by continuity \eqref{SDE tau} holds from time zero.
As a consequence, pathwise uniqueness gives the desired identification.
\end{proof}

\section{The stochastic symplectic area process}

In this section we introduce and study the symplectic area swept out by the path of a Brownian motion $Z(t),t\ge0$ on $\mathbf{X}$.
Mimicking Paul Lévy's approach in the complex plane (\cite{Levy1950}), we close this path by a geodesic toward its starting point, and define a filling of the resulting loop over which we integrate the symplectic form to obtain the stochastic symplectic area process $S(t),t\ge0$.
Our main results are a conditional characteristic function for $S(t),t\ge0$ (Theorem~\ref{characteristic function area}) and the derivation of a Cauchy limit for $S(t)/t,t\ge0$ (Theorem~\ref{Cauchy limit}). 

The group $U$ acts on $\mathbf{X}$ by holomorphic isometries. Hence, $u^{*}\omega=\omega$ and, for every oriented smooth surface $\Sigma$ and $u\in U$,
\[
    \int_{u\cdot\Sigma}
        \omega
    =
    \int_{\Sigma}
        \omega.
\]
The action of $U$ also preserves Brownian motion and minimizing geodesics. We may thus, without loss of generality, move the starting point of the Brownian motion to $o=eK \in U_0$, which we do throughout this section.


\subsection{Definition and first properties}

Let $o=eK$ and identify the chart $U_0$ with $V$. 
Unlike its noncompact dual, $\mathbf{X}$ does not admit a global Kähler potential.
However, in the chart $U_0$ the Kähler form associated with the \emph{genus-normalized compact Bergman Hermitian metric} has the potential 
\[
    \Phi(z)=\frac{1}{2\gamma}\log\det B_c(z,z)
    =\frac{1}{2}\sum_{j=1}^r\log(1+\lambda_j(z)^2).
\]
Set $\alpha=d^c\Phi$ for the $d^c$-form associated with the canonical Kähler potential on $U_0$. It satisfies $d\alpha=\omega$ on $U_0$.

We first explain the geometric meaning of the stochastic process we will study.
Let $z\in U_0$ with polar decomposition $z = k\cdot \sum_{j=1}^r \lambda_j e_j$.
Following the construction leading to the exponential map at the origin for the noncompact dual in Corollary~4.8 of \cite{Loos1977} and substituting the Hermitian Jordan Triple System $\{\}$ by $-\{\}$, one can prove that a geodesic from $o$ to $z$ is given by
\[
    \gamma_{oz}(s)
    =
    k\cdot \sum_{j=1}^r
        \tan(s\, \tau_j)
        e_j
\]
where $\tau_i = \arctan \lambda_i$. This geodesic is the unique distance minimizing geodesic from $o$ to $z$ and satisfies
\[
    \int_{\gamma_{oz}[0,1]} \alpha = 0.
\]
Indeed, by Proposition 2.4 and 2.6 in \cite{BechClercOrsted2018}, the cut locus of $o$ is the complement of an affine big cell that can be identified with $U_0$ in our construction.
Moreover, one can see that the integral vanishes from the explicit computation of $\alpha$ in the proof of Corollary~\ref{martingale representation for S} later in this subsection together with the fact that the \emph{compact Bergman operator} preserves the subspaces in the Peirce decomposition (\ref{action bergman}) and acts on each of them as a multiplication by a real scalar.

Now let $\sigma:[0,T]\to U_0$ be a piecewise smooth path with $\sigma(0)=o$. We close the path using the unique distance minimizing geodesic $\gamma_{\sigma(T)\to o}$ defined above and define a filling $\Sigma_\sigma$ of 
the resulting loop
as follows.
The function
\[
    H(s,t)
    =
    \exp_o\left(
        s \exp_o^{-1}(\sigma(t))
    \right)
    ,\qquad
    D:=(s,t)\in [0,1]\times[0,T],
\]
defines, when $D$ is orientated by $ds \wedge dt$, a parametrized surface $\Sigma_\sigma$ whose symplectic area is given by 
\[
    \int_{\Sigma_\sigma}\omega
    :=
    \int_D H^* \omega
    =
    \int_0^T \int_0^1
        \omega_{H(s,t)}(\partial_s H(s,t),\partial_t H(s,t))
    ds dt
    ,
\]
Applying Stokes' theorem on the rectangle $D$ (separately on each strip in the second variable where $\sigma$ is smooth) therefore yields
\[
    \int_{\Sigma_\sigma}\omega
    =\int_\sigma\alpha
     +\int_{\gamma_{\sigma(T)\to o}}\alpha
    =\int_\sigma\alpha.
\]
Thus the signed symplectic area is independent of the filling chosen
inside $U_0$ and only depends on the path $\sigma$ itself. The restriction to $U_0$ matters: fillings in the whole
compact manifold can have different symplectic areas.

Let $(Z(t),t\ge0)$ be a Brownian motion on $\mathbf{X}$ started at $o$.
Since $\mathbf{X}\setminus U_0$ is polar for the Brownian motion, it remains in $U_0$ almost surely.
The previous discussion prompts us to define the area swept out by its (non piecewise smooth) path
up to time $t\ge0$ as the Stratonovich line integral
\[
S(t)=\int_{Z[0,t]} \alpha
.
\]

The remainder of this subsection is devoted to deriving a representation of $S(t),t\ge0$ in terms of Itô integrals against Brownian motions.

\begin{lemma}\label{grad lambda}
Let $e\in\mathrm{reg}(V)$ be of the form $e=\sum_{i=1}^r \lambda_i e_i$ for fixed Jordan frame $(e_1,\dots,e_r)$. Then the Riemannian gradient of $\lambda_i,i=1,\dots,r$ with respect to the Bergman metric are given by
\[
    \nabla\lambda_i(e)= (1+\lambda_i^2(e))^2 e_i.
\]
\end{lemma}

This result is the compact type counterpart of Lemma~3 in \cite{BaudoinReber2026} for the noncompact type, although the proof we provide below is slightly different.

\begin{proof}
By the Peirce block decomposition of the Bergman operator, for $1\le i\le r$, it holds
\[
B_c(e,e)\big|_{V_{ii}}=(1+\lambda_i^2)^2\,\mathrm{Id},
\qquad \text{hence} \qquad
B_c(e,e)^{-1}e_i=(1+\lambda_i^2)^{-2}e_i .
\]
Therefore, as $e_i,e_j$ are \emph{orthogonal} tripotents we obtain
\[
h_e(e_i,e_j)=\frac{1}{\gamma}\big(B_c(e,e)^{-1}e_i \mid e_j\big)
=(1+\lambda_i^2)^{-2}\delta_{ij}=g_e(e_i,e_j).
\]

Since $e$ lies in $\mathrm{reg}(V)$, $\lambda: z \mapsto (\lambda_1(z),\cdots,\lambda_r(z))$ is smooth on some neighborhood of $e$. We claim that, for any $v\in V$,
\[
(d\lambda_i)_e(v)
=
\mathbf{Re}\left(\mathrm{proj}_{V_{ii}}(v)\right),
\]
Indeed, consider a smooth curve $\gamma:(-\varepsilon,\varepsilon) \to V$ with $\gamma(0)=e$ and $\gamma'(0)=v$. Then, writing $\gamma(t)=k(t) \cdot e(t)$ with $k(t) \in K$, $k(0)=\mathbf{Id}$ and $e(t)=\sum_{i=1}^r \lambda_i(t) e_i$ we get
\[
e'(t)=(k(t)^{-1} \gamma (t))'=-k(t)^{-1}k'(t)k(t)^{-1} \gamma (t)+k(t)^{-1}\gamma'(t).
\]
Therefore, we have
\[
e'(0)=-k'(0) e+v.
\]
Projecting  both sides of the equality in the Peirce decomposition on $V_{ii}$, and using Lemma~2 in \cite{BaudoinReber2026} yields the claimed identity because $k'(0) \in \mathfrak{k}$ acts on $V$ as a skew-symmetric automorphism satisfying the identity
\begin{align*}
\phi( \{ x \, y \, z \})=\{ \phi(x) \, y \, z \}+\{ x \, \phi(y) \, z \}+\{ x \, y \, \phi(z) \}.
\end{align*}
We refer to Step 1 in the proof of Theorem~3 in \cite{BaudoinReber2026} for a detailed similar reasoning. 
As a consequence, for every $i$ and $j,k$ with $j\neq i$ or $k\neq i$, we have $(d\lambda_i)_e(V_{jk})=0$. In particular, by definition of the gradient, for $v=e_j$ we get
\[
g_e(\nabla\lambda_i (e) , e_j)=\delta_{ij}.
\]
Since the subspaces $V_{ij}$ in the Peirce decomposition are pairwise $g_e$-orthogonal, and as the vectors $e_j,j=1,\dots,r$ satisfy
$g_e(e_i,e_j)= (1+\lambda_j^2)^{-2} \delta_{ij}$, the desired identity is proved.
\end{proof}

Let $f: V \to \mathbb{R}$ be a smooth $K$-invariant function, that is, $f(k\cdot z) = f(z), \;\; \forall k \in K, z\in V$. Then $\nabla f$ is $K$-equivariant in the sense that $\nabla f(k\cdot z) = k \cdot \nabla f(z)$ for any $z\in V$. As a consequence, to derive $\nabla f$ it suffices to find $\nabla f(e)$ for $e=\sum_{i=1}^{r}\lambda_ie_i$ and write it as a $K$-invariant form.

\begin{corollary}\label{martingale representation for S}
Let $(Z(t))_{t \ge 0}$ be a Brownian motion on $\mathbf{X}$ started at $o$, and let $\lambda_i(t)$, $1 \le i \le r$, be the spectral values of $Z(t)$. Then, there exists a Brownian motion $(\zeta(t))_{t \ge 0}$ in $\mathbb{R}^r$ such that 
\[
S(t) = \frac{1}{2} \sum_{i=1}^r \int_0^t \lambda_i(s) d\zeta_i(s), \quad t \ge 0.
\]
\end{corollary}

\begin{proof}
One can proceed as in the proof of Corollary~1 in \cite{BaudoinReber2026}, replacing $-\lambda_j^2$ by $\lambda_j^2$ and $B$ by $B_c$.
As $\Phi$ is smooth and $\mathrm{reg}(V)$ is dense in $V$, it is enough to compute $\nabla \Phi$ on the former set.
At a regular radial point $e=\sum_j\lambda_j e_j$, Lemma~\ref{grad lambda} gives
\[
\nabla\Phi(e)=\sum_{j=1}^r\frac{\lambda_j}{1+\lambda_j^2}\nabla\lambda_j(e)=\sum_{j=1}^r\lambda_j(1+\lambda_j^2)e_j=B_c(e,e)^{1/2}e.
\]
By $K$-equivariance and continuity of $\Phi$, we therefore have $\nabla\Phi(z)=B_c(z,z)^{1/2}z$ for every $z\in V$. 
Applying the identity $\alpha^\sharp=\frac12J\nabla\Phi$, one can then obtain
\[
\alpha_z(v)=-\frac{1}{2\gamma}\mathbf{Im}\bigl(B_c(z,z)^{-1/2}z\mid v\bigr).
\]
The local martingale property of $S$, given by Theorem~1 in \cite{BaudoinReber2026}, together with Theorem~\ref{Theorem EDS} and the self-adjointness of $B_c$, now gives
\[
S(t)
=-\frac{1}{2\sqrt{\gamma}}\int_0^t\mathbf{Im}\bigl(Z(s)\mid d\beta(s)\bigr)
=-\frac{1}{2\sqrt\gamma} \int_0^t \mathbf{Im} \left(   e(s) | k(s)^{-1} \cdot d\beta(s) \right).
\]
As in \cite{BaudoinReber2026}, we used the polar decomposition to write $Z(t)=k(t) \cdot e(t)$ where $k(t) \in K$ and $e(t)=\sum_{i=1}^r \lambda_i(t) e_i$.
Since $k$ acts isometrically, the process $W(t):=\int_0^t k(s)^{-1} \cdot d\beta(s)$ is a complex Brownian motion on $(V,(\cdot |\cdot))$. Finally, setting $\zeta_i(t)=-\sqrt{\gamma}^{-1} \mathbf{Im} \left(  e_i  | W(t) \right)$, the conclusion then follows thanks to the Lévy's characterization of Brownian motion.
\end{proof}

\subsection{Characteristic function of the stochastic area}

We derive the counterpart of the conditional characteristic function proved by Paul Lévy \cite{Levy1950} for the area enclosed between the path of a Brownian motion up to some time $t\ge0$ and its chord in the complex plane. To this end, we rely on the Yor's transform approach introduced in \cite{Yor1980}.
To begin with, we study the joint process $(\tau(t), S(t))_{t \ge 0}$. 

\begin{proposition}\label{skew product area}
Let $(Z(t))_{t \ge 0}$ be a Brownian motion on $\mathbf{X}$ started at $o$, and let $\lambda_i(t)$, $1 \le i \le r$, denote the spectral values of $Z(t)$. Let $(S(t))_{t \ge 0}$ be the associated stochastic area process, and set $\tau_i(t)=\arctan(\lambda_i(t))$.  Then the process
\[
(\tau(t), S(t))_{t \ge 0}
\]
is a diffusion with generator
\[
\frac{1}{2}\mathcal{L}_{a,1,2 b}
\;+\;
\frac{1}{8} \left(\sum_{i=1}^r \tan(\tau_i)^2 \right)
\frac{\partial^2}{\partial s^2},
\]
where $\mathcal{L}_{a,1,2 b}$ is given by \eqref{radial generator}.
\end{proposition}

\begin{proof}
    One can follow the proof of Proposition~1 in \cite{BaudoinReber2026}, 
    replacing $\Omega$ by $V$, $B$ by $B_c$, $1-\lambda_j^2$ by $1+\lambda_j^2$, $\arctanh$ by $\arctan$, and $\tanh$ by $\tan$.
    Indeed, $(\tau(t))_{t \ge 0}$ is a diffusion with generator $\frac{1}{2}\mathcal{L}_{a,1,2b}$ by Theorem~\ref{spectral diffusion compact} while the martingale representation in Corollary~\ref{martingale representation for S} yields
    \[
        \langle S \rangle(t)
        =
        \frac{1}{4}\sum_{i=1}^r\int_0^t\tan(\tau_i(s))^2\,ds.
    \]
    The exact same orthogonality argument as in \cite{BaudoinReber2026} then gives $\langle\tau_i,S\rangle=0$ for every $i$, whence the conclusion. 
\end{proof}

We can now derive the announced formula using the Yor transform.

\begin{theorem}\label{characteristic function area}
    Let $t>0$, $\alpha >0$ and $\tau \in \mathcal{C}$, then
    \begin{align*}
\mathbb{E}\left( e^{i\alpha S(t)} \mid \tau(t)= \tau \right) & =\mathbb{E}\left( e^{-\frac{\alpha^2}{8}  \sum_{i=1}^r \int_0^t \tan(\tau_i(s))^2\,ds } \mid \tau(t)= \tau \right) \\
 &=e^{-n\alpha t/2} \frac{p^{a,1+\alpha,2 b-\alpha }_t(\tau(0),\tau)}{p^{a,1,2 b}_t(\tau(0),\tau)}\prod_{i=1}^r \left( 4 \cos (\tau_i(0)) \cos (\tau_i)  \right)^{\alpha /2},   
    \end{align*}
    where $p^{k_1,k_2,k_3}_t$ is the heat kernel of the Heckman-Opdam Laplacian $\frac{1}{2}\mathcal{L}_{k_1,k_2,k_3}$.
\end{theorem}

\begin{proof}
    The proof is similar to the one of Theorem~5 in \cite{BaudoinReber2026}, with the hyperbolic functions substituted with their trigonometric counterparts.

    By Dubins-Schwarz, $(\tau,S)$ admits a skew-product representation $(\tau,W_{\langle S\rangle})$ where $W$ is a standard Brownian motion. As there is no cross-term in the generator of $(\tau,S)$ derived in Proposition~\ref{skew product area}, we have $\langle\beta_i,S\rangle=0$ for every $i$, where $\beta$ drives \eqref{SDE tau}, whence $W$ can be chosen independent of $\tau$ by Knight's theorem and strong uniqueness for \eqref{SDE tau}.
    As a consequence, we have
    \begin{align}\label{conditional expectation}
    \mathbb{E}\left( e^{i\alpha S(t)} \mid \tau(t)= \tau \right)=\mathbb{E}\left( e^{-\frac{\alpha^2}{8}  \sum_{i=1}^r \int_0^t \tan(\tau_i(s))^2\,ds } \mid \tau(t)= \tau \right).
    \end{align}
    For $\beta$ the Brownian motion in $\mathbb R^r$ that drives the stochastic differential equation for $\tau$, we consider
    \[
    D_\alpha (t) =\exp \left( - \frac{\alpha}{2} 
    \sum_{i=1}^r \int_0^t \tan(\tau_i(s))\,d\beta_i(s)-\frac{\alpha^2}{8} \sum_{i=1}^r \int_0^t \tan(\tau_i(s))^2\,ds\right).
    \]
    Itô's formula applied to $\ln \cos \tau_i(t)$ allows us, after computations similar to those for the hyperbolic counterpart in \cite{BaudoinReber2026}, to write
    \begin{align}\label{martingale formula}
    D_\alpha (t)=e^{n\alpha t/2} \exp \left( -\frac{\alpha^2}{8} \sum_{i=1}^r \int_0^t \tan(\tau_i(s))^2\,ds\right) \prod_{i=1}^r \left( \frac{\cos \tau_i(t)}{\cos \tau_i(0) }\right)^{\alpha/2 }
    .
    \end{align}
    Note that $D_\alpha$ is bounded on every finite interval since $\alpha>0$, $\cos\tau_i(0)>0$
    and $\cos$ is bounded. 
    Hence $D_\alpha (t)$  is a true martingale and we can consider the probability measure defined by
    \[
    \mathbb{P}^\alpha_{\mathcal F_t}= D_\alpha (t) \; \mathbb{P}_{\mathcal F_t}
    \]
    where $\mathcal{F}_t$ is the natural filtration of the Brownian motion $\beta$.
    Applying Girsanov's theorem and proceeding as in the mentioned proof, one can then see that $\tau$ is under $\mathbb{P}^\alpha$ a diffusion with generator $\frac{1}{2}\mathcal{L}_{a,1+\alpha,2 b-\alpha}$.

    To conclude, consider a bounded Borel function $f$ on $\overline{\mathcal{C}}$ and write 
    \begin{align*}
    \mathbb{E} \left( \exp \left( -\frac{\alpha^2}{8}  \sum_{i=1}^r \int_0^t \tan(\tau_i(s))^2\,ds\right) f(\tau(t))\right)
     &=e^{-n\alpha t/2}\mathbb{E}_\alpha \left(  \prod_{i=1}^r \left( \frac{\cos \tau_i(0)}{\cos \tau_i(t) }\right)^{\alpha /2} f(\tau(t))\right).
    \end{align*}
    Using \cref{compact HO measure}, one can express the last two expectations as integrals with respect to the same measure $m_{a,1,2b}$.
    Identifying the integrands, computations similar to those in \cite{BaudoinReber2026} conclude.
\end{proof}

\begin{remark}
    Contrary to the noncompact case \cite[Theorem~5 and Remark~1]{BaudoinReber2026}, one cannot immediately derive the same formula for negative $\alpha$ to derive a relation between heat kernels $p_t^{k}$ with shifted multiplicities. 
    Indeed, with $-1<\alpha<0$, it is known \cite[Proposition~3.1]{demni2009beta} that the process $\tau$ with generator $\frac{1}{2}\mathcal{L}_{a,1+\alpha,2 b-\alpha}$ reaches the wall $\tau_1 = \pi/2$ almost surely in finite time.
    Consequently, $D_\alpha$ cannot be a true martingale on every finite time interval. Otherwise, Girsanov's theorem would yield that the spectral values process is the shifted diffusion under a measure absolutely continuous with respect to the original measure. But we know that under the latter, the wall $\tau_1=\pi/2$ is never reached, hence a contradiction with the preceding hitting result arises.
\end{remark}

\begin{remark}[Comparison with type~I spaces]
    In the type~I case, the stochastic symplectic area was already studied in \cite{BaudoinWang2021} for the compact Grassmannian
    $
        \operatorname{Gr}_{\mathbb{C}}(k,N), k\le N/2.
    $
    It corresponds to the parameters
    $
        \gamma=N, a=2, r=k, b=N-2k, n=k(N-k).
    $
    If $A_{\mathrm{St}}$ denotes the stochastic area used in this reference, comparison of the Kähler potentiel used there with the one we defined earlier gives
    \[
        A_{\mathrm{St}}=-2S.
    \]

    In particular, in rank one we have $\operatorname{Gr}_{\mathbb{C}}(1,N)=\mathbb{CP}^{N-1}$, $b=N-2$, and $n=N-1$. This case has also been investigated in \cite{BaudoinWang2017}. Integrating Theorem~\ref{characteristic function area} against the endpoint law gives, for $\alpha>0$,
    \begin{align*}
        \mathbb E\left[e^{i\alpha S(t)}\right]
        & =e^{-(N-1)\alpha t/2}
        \cos\!\left(\tau(0)\right)^{\alpha/2}
        \mathbb E_{2,1+\alpha,2(N-2)-\alpha}
        \left[\cos(\tau(t))^{-\alpha/2}\right].
    \end{align*}
    The subscripts of $\mathbb E_{k_1,k_2,k_3}$ specify the radial generator $\frac12\mathcal L_{k_1,k_2,k_3}$. If $\tau(0)=0$, replacing the Fourier parameter $\lambda$ by $\alpha/2$ identifies this formula with \cite[Corollary~2.8]{BaudoinWang2017}.
    The same substitution in the conditional characteristic function recovers \cite[Theorem~2.7]{BaudoinWang2017}.
    Likewise, specializing \cite[(4.5), proof of Lemma~4.4]{BaudoinWang2021} to the rank one and considering $\alpha_{BW}=\alpha/4$ in their formula matches the expectation above once we set $\rho_i=\cos(2\tau_i)$.
    
    For higher rank, \cite{BaudoinWang2021} uses a Vandermonde transform to express the radial heat kernel in terms of independent Jacobi diffusions and relies on Karlin–McGrego formula. The availability of this method is specific to the case $a=2$, while the Jordan triple description we develop gives the formulas for the remaining types, in particular for the exceptional compact spaces.
\end{remark}

\subsection{Asymptotics of the stochastic symplectic area process}

We derive a Cauchy limit for $S(t)/t$ as $t$ goes to $\infty$. To this end, we first adapt Proposition~3.4 from \cite{RemlingRosler2011} on the asymptotics of the heat kernel to a case where the multiplicities are allowed to vary together with $t$.

\begin{lemma}\label{lemma cv ratio kernels}
    Let
    $
        M 
        = 
        \left\{
            (k_1,k_2,k_3)\in\mathbb{R}^3
            :
            k_1\ge1,
            k_2\ge1,
            k_2 + k_3 \ge 1
        \right\},
    $
    then for any compact subset $K$ of $M$, we have the convergence
    \[
        p^{k_1,k_2,k_3}_t(x,y)
        \xrightarrow[t\to\infty]{}
        \left(
            \int_{\bar{\mathcal{C}}}dm_{k_1,k_2,k_3}(\tau)
        \right)^{-1}
    \]
    uniformly on $K\times \bar{\mathcal{C}} \times \bar{\mathcal{C}}$.
\end{lemma}

\begin{proof}
    From \eqref{reflection compact heat kernel} and the relation
    $\iota_\#m_k=2^{-rk_3}m_{T(k)}$ established above it, it is enough to deal with the case where $K$ is a subset of $\mathbb{R}^3_{\ge0}$, replacing if necessary $K$ by the compact set
    \[
        K^\#
        =
        (K\cap\{k_3\ge0\})
        \cup
        T(K\cap\{k_3\le0\})
    \]
    where $T(k)\in\mathbb{R}^3_{\ge0}$ whenever $k_1\ge1$, $k_2\ge1$, $k_2+k_3\ge1$ and $k_3\le0$.

    We now adapt the proof of Proposition~3.4 in \cite{RemlingRosler2011} using the notation introduced above and in Subsection~\ref{spectral values diffusion}.
    Since $R_0^k=1$, we have by definition
    \[
        r_0(k)
        =
        \left(
            \int_{\bar{\mathcal{C}}}dm_k(\tau)
        \right)^{-1}.
    \]
    As a consequence, to prove the claim it suffices to show
    \[
        \sup_{\substack{k\in K\\x,y\in\bar{\mathcal{C}}}}
        \left|
            p_t^k(x,y)-r_0(k)
        \right|
        \le
        C_K
        \sum_{\lambda\in\Lambda^+\setminus\{0\}}
        (1+|\lambda|)^{N_K}
        e^{-|\lambda|^2t/2}.
    \]
     Indeed, the upper-bound goes to zero as $t\to\infty$ by dominated convergence, since the series with $t=1$ converges and every term in the sum tends to zero as $t\to\infty$.
     
    We now prove the estimate.
    From \eqref{compact heat kernel expansion}, since
    $|R_\lambda^k(x)|\le1$---see
    \cite[(3.3)]{RemlingRosler2011}---we have
    \[
        \left|
            r_\lambda(k)
            e^{-\theta_\lambda(k)t/2}
            R_\lambda^k(x)R_\lambda^k(-y)
        \right|
        \le
        r_\lambda(k)e^{-|\lambda|^2t/2},
    \]
    where we used $\theta_\lambda(k)\ge|\lambda|^2$, since $\lambda\in\Lambda^+$ implies $\langle \lambda, \rho(k)\rangle \ge0$.

    Observe that for our root system, since $\lambda_\alpha\ge0$, $k_1\ge1$, $k_2\ge1$ and $k_3\ge0$, the arguments of the Gamma functions in that formula are all bounded away from the origin, uniformly for $k\in K$.
    Since $m_k(\bar{\mathcal{C}})$ and $f_\alpha^k(0)$ are positive and continuous in $k$, the factor
    \[
        \frac{1}{m_k(\bar{\mathcal{C}})}
        \prod_{\alpha\in\mathcal{R}_+}
        \frac{1}{f_\alpha^k(0)}
    \]
    in \eqref{norm compact Jacobi polynomial} is bounded for $k\in K$. We are therefore left with upper bounding $f_\alpha^k(2\lambda_\alpha)$ using similar arguments as for the proof of Lemma~3.3 in \cite{RemlingRosler2011}.

    First, notice
    \[
        0
        \le
        2\lambda_\alpha
        =
        \frac{2\langle\lambda,\alpha\rangle}
             {\langle\alpha,\alpha\rangle}
        \le
        \frac{2|\lambda|}{|\alpha|}
    \]
    so that
    \[
        1+2\lambda_\alpha
        \le
        2\max(1,|\alpha|^{-1})(1+|\lambda|).
    \]
    By the functional equation of the gamma function and using that $\log\Gamma$ is convex on $\mathbb{R}_{>0}$, we have, for $x>0$ and $d\ge0$,
    \[
        \frac{\Gamma(x+d)}{\Gamma(x)}
        \le
        (x+d)^d
        \le
        (1+d)^d(1+x)^d.
    \]
    Hence uniformly in $k\in K$ we obtain an upper bound for $f_\alpha^k(2\lambda_\alpha)$ when $\lambda\in\Lambda^+$ and $\alpha\in\mathcal{R}_+$ of the form
    \[
        f_\alpha^k(2\lambda_\alpha)
        \le
        C_K(1+|\lambda|)^{N_K}
    \]
    for some constants $C_K>0$ and $N_K\ge0$ depending only on $K$.

    Since $\mathcal{R}_+$ is finite, \eqref{norm compact Jacobi polynomial} yields, relabeling these constants if necessary,
    \[
        r_\lambda(k)
        \le
        C_K(1+|\lambda|)^{N_K},
        \qquad k\in K,\quad\lambda\in\Lambda^+.
    \]
    This proves the announced estimate and completes the proof.
\end{proof}

We are now ready to derive the asymptotic behavior of the stochastic area.

\begin{theorem}\label{Cauchy limit}
    As $t\to\infty$, we have the convergence in distribution
    \[
        \frac{1}{t}S(t)
        \;\Longrightarrow\;
        \mathcal{C}_{n/2},
    \]
    where $\mathcal{C}_s$ denotes the Cauchy distribution with scale parameter $s$.
\end{theorem}

\begin{proof}
    By \eqref{conditional expectation}, the
    characteristic function of $S(t)$ is even.
    Let
    $
        k_t=\left(a,1+|\alpha|/t,2b-|\alpha|/t\right)
    $
    for any $\alpha\in\mathbb R$.
    Integrating the heat-kernel formula from Theorem~\ref{characteristic function area} against the law of $\tau(t)$ gives
    \begin{equation}
    \label{characteristic function S(t)/t}
    \begin{split}
    \mathbb E\left(e^{i\alpha S(t)/t}\right)
    &=
    e^{-n|\alpha|/2}
    \left(\prod_{i=1}^r(4\cos\tau_i(0))^{|\alpha|/(2t)}\right)
    \\
    &\qquad\times
    \int_{\bar{\mathcal C}}
    \left(\prod_{i=1}^r\cos(\tau_i)^{|\alpha|/(2t)}\right)
    p_t^{k_t}(\tau(0),\tau)\,dm_{a,1,2b}(\tau).
    \end{split}
    \end{equation}
    The triples $k_t$ converge to $(a,1,2b)$ and belong to a compact
    subset of $M$ for $t\ge1$. Moreover,
    \[
        dm_{k_t}(\tau)
        =
        \left(\prod_{i=1}^r(2\cos\tau_i)^{|\alpha|/t}\right)\,dm_{a,1,2b}(\tau),
    \]
    so dominated convergence yields, as the integrand is bounded by $2^{r|\alpha|}$ for $t\ge1$,
    \[
        \int_{\bar{\mathcal C}}dm_{k_t}(\tau)
        \longrightarrow
        \int_{\bar{\mathcal C}}dm_{a,1,2b}(\tau),
        \qquad
        \text{as $t\to\infty$}.
    \]
    Consequently, Lemma \ref{lemma cv ratio kernels} gives, uniformly in $\tau\in\bar{\mathcal C}$, the convergence
    \[
        p_t^{k_t}(\tau(0),\tau)
        \longrightarrow
        \left(\int_{\bar{\mathcal C}}dm_{a,1,2b}\right)^{-1},
        \qquad
        \text{as $t\to\infty$}
        .
    \]
    Then there exists $C\ge0$ such that, for all sufficiently large $t\ge0$, we have $\sup_{\tau\in\overline{\mathcal C}}p_t^{k_t}(\tau(0),\tau)\le C$.
    Moreover, note that $0\le\prod_i\cos(\tau_i)^{|\alpha|/(2t)}\le1$ and this product
    converges to $1$ in $\mathcal C$ with $m_{a,1,2b}(\overline{\mathcal C}\setminus\mathcal C)=0$.
    Hence the integral in \cref{characteristic function S(t)/t}
    tends to $1$ by dominated convergence.
    Finally, since $0\le\tau_i(0)<\pi/2$ for every $i=1,\ldots,r$, the initial-point factor also tends to $1$. We therefore have the convergence
    \[
        \lim_{t\to\infty}\mathbb E\left(e^{i\alpha S(t)/t}\right)
        =e^{-n|\alpha|/2}.
    \]
    The conclusion then follows from L\'evy's continuity theorem.
\end{proof}

In the noncompact case, the asymptotics of the stochastic symplectic area process $S^{nc}(t),t\ge0$ is derived in \cite[Theorem~4]{BaudoinReber2026}:
\[
\frac{1}{\sqrt{t}}\, S^{nc}(t)
\;\Longrightarrow\;
\mathcal{N}\!\left(0,\frac r4\right).
\]
A heuristic geometric interpretation of the difference with the compact case can be proposed as follows:
\begin{itemize}
    \item On the noncompact dual, the Brownian motion escapes to the infinity, while the riemannian norm of the \(d^c\)-form $\alpha$ associated with the global Kähler potential remains bounded.
    
    \item By contrast, in the compact case, the Brownian motion repeatedly approaches the cut locus $\mathbf{X}\setminus U_0$ of 
    $o=eK \in U_0$, although this set is polar.
    Indeed, by ergodic theorem, or because of the heat-kernel convergence in Lemma~\ref{lemma cv ratio kernels},
    \[
        \liminf_{t\to\infty}d(Z(t),\mathrm{X}\setminus U_0)=0.
    \]
    Since the riemannian norm of $\alpha$ diverges at the cut locus, these repeated approaches can produce large areas fluctuations.

\end{itemize}

\begin{remark}[Comparison with known Type I cases]
    With $n=k(N-k)$, the specialization of Theorem~\ref{Cauchy limit} to $\operatorname{Gr}_{\mathbb C}(k,N)$ reads
    \[
        \frac{2S(t)}{t}
        \Longrightarrow
        \mathcal C_{k(N-k)}.
    \]
    After the identification $A_{\mathrm{St}}=\pm2S$, this is Proposition~4.5 in \cite{BaudoinWang2021}.
    Similarly, the choice $k=1$ gives Theorem~2.9 in \cite{BaudoinWang2017} for projective spaces. 
\end{remark}

\section{The Jordan determinant winding process in tube domains}

In this section, the underlying Jordan triple system is assumed to be of tube type, so that a Jordan determinant is available. Following \cite{BaudoinReber2026}, we define the associated winding process and derive its conditional characteristic function in Theorem~\ref{characteristic function dc log det}. We then show in Corollary~\ref{Cauchy limit winding} that, after division by $t$, this process converges in distribution to a Cauchy law.

\subsection{Definition and first properties}

Let $(V,\{,,\})$ be the Hermitian positive Jordan triple system identified with the chart $U_0$ of the irreducible compact hermitian symmetric space $\mathbf{X}$.
From the Jordan triple system, for any $y\in V$ one can define the Jordan algebra $V^{(y)}$ by endowing $V$ with the product $\circ_y$ defined by
\[
    x \circ_y z = \frac{1}{2}\{ xyz \}.
\]
For the tube type, a natural choice of $y$ yields a unital Jordan algebra.
Indeed, for $(e_1,\dots,e_r)$ a Jordan frame let $e=\sum_{i=1}^r e_i$. It is a maximal tripotent satisfying
\[
    V_0(e)= 0,
    \quad
    V_1(e)= \bigoplus_{i=1}^r V_{i0}=0,
    \quad
    V_2(e) = \bigoplus_{i,j=1}^{r} V_{ij} = V,
\]
so that $e \circ_e x= x$ for every $x\in V$.
We refer to the monograph \cite{FarautKoranyi1994} for an exposition of the the theory of tube type domains.

Following Proposition~IV.3.1 in Part~V of \cite{Book_complexdomains}, there exist polynomial maps 
\[
    m_j: V\times \bar{V} \longrightarrow \mathbb{C} \quad (1 \le j \le r)
\]
homogeneous of bidegree $(j,j)$ such that the minimal polynomial of $x$ in $V^{(e)}$ divides the \emph{generic minimal polynomial} $T \mapsto m(T,x,e)$ defined by
\[
    m(T,x,e)
    =
    T^r
    +\dots
    + (-1)^j m_j(x,e)T^{r-j}
    +\dots
    +(-1)^r m_{r}(x,e)
    .
\]
The Jordan determinant of $x$ in the unital Jordan algebra $V^{(e)}$ is then defined by
\[
    \Delta(x,e)
    =
    m_{r}(x,e)
    =
    (-1)^{r}
    m(0,x,e)
\]
which is holomorphic once $e$ is fixed since $x \mapsto m_r(x,e)$ is a polynomial function of $(x_i,1\le i \le n)$.

Writing $x=\sum_{i=1}^r \lambda_i(x) e_i$ and $y=\sum_{i=1}^r \lambda_i(y) e_i$, from the proof of (4.16) in \cite{Loos1977} we have
\[
    \Delta(x,e)
    = 
    \prod_{i=1}^r \lambda_i(x) \lambda_i(e),
    \qquad \text{and} \qquad
    \Delta(k\cdot x, k\cdot e) 
    = 
    \Delta(x,e),
\]
where $k\cdot e$ is another maximal tripotent.
This last fact can be seen from direct computations since $k$ is an automorphism of the Jordan Triple System. 
As a consequence the quantity on both sides of the equation is a Jordan determinant but for different unit Jordan algebra structures.

A direct application of Theorem~4 in \cite{mccrimmon1967generically} which is detailed right after the theorem's statement yields
\[
    \Delta(k\cdot z,e)
    =
    \Delta(z, k^{-1}\cdot e)
    =
    \Delta(z,e) \Delta(e,k^{-1}\cdot e)
    ,\qquad
    k\in K, z\in\ V.
\]

For $z\in V$ whose spectral decomposition in the Jordan frame $(e_1,\dots,e_r)$ is given by $z = k \cdot \sum_{i=1}^r \lambda_i e_i$, we then have 
\[
\Delta(z,e)
=\Delta\left(\sum_{i=1}^r\lambda_i e_i,k^{-1}\cdot e\right)
=\Delta\left(\sum_{i=1}^r\lambda_i e_i,e\right)
  \Delta(e,k^{-1}\cdot e)
=\Delta(e,k^{-1}\cdot e)\prod_{i=1}^r\lambda_i(z).
\]
and taking $z=k^{-1}\cdot e$ we get, as $\Delta$ is conjugate-holomorphic in the second variable,
\[
    1
    = 
    \Delta(k^{-1}\cdot e,k^{-1}\cdot e)
    =
    \Delta(k^{-1}\cdot e,e)
    \Delta(e,k^{-1}\cdot e)
    =
    |\Delta(k^{-1}\cdot e,e)|^2
    ,
\]
whence $|\Delta(k^{-1}\cdot e, e)|=1$. This prompts us to define the Jordan determinant
\[
\mathrm{det}_{\mathcal J}:=\Delta(\cdot,e)
\]
and the function $\mathcal J$ defined on $V$ by
\[
    \mathcal J(z)
    =
    |\mathrm{det}_{\mathcal J} (z)|
    =
    \prod_{i=1}^r \lambda_i(z)
\]
Notice that for $z\neq 0$ we have $\mathcal J (z) = \sqrt{\Delta(z,z)}$. As the coefficients of the polynomial $s\mapsto m(s,z,z)$ used in the definition of $\Delta$ are polynomial functions of $(z_i,\bar{z}_j:1 \le i,j\le n)$, it follows that $\mathcal J $ is a smooth function of $z\in V^{\star}:=\left\{  z \in V :  \lambda_r(z) >0 \right\}$.

Writing $\log$ for a local branch of
the complex logarithm, we have
\[
    \log \mathrm{det}_{ \mathcal J} = \log |\mathrm{det}_{\mathcal J}| + i \arg(\mathrm{det}_{\mathcal J})
\]
so that a direct application of the Cauchy-Riemann equation to the holomorphic function $\mathrm{det}_{\mathcal J}$ allows us to define the $d^c$-log-determinant $\theta$ as
\[
    \theta 
    := 
    2 d^c \log \mathcal J
    =
    2 d^c \log |\mathrm{det}_{ \mathcal J}|
    = 
    d \arg (\mathrm{det}_{ \mathcal J})
\]
and $\theta$ defined this way is a non-exact closed form that does not depend on the choice of maximal tripotent $e$ that we made or the choice of the principal branch of the logarithm.

The goal of the section is to study the $d^c$ $\log$-determinant form process which is defined as the Stratonovich line integral
\[
A(t)=\int_{Z[0,t]} \theta
\]
where $Z(t),t\ge0$ is a Brownian motion started in $U_0$.
Note that $\theta$ is only defined in the set 
\[
V^{\star}=\left\{  z \in V :  \lambda_r(z) >0 \right\},
\]
but that the complement $\mathbf{X}\setminus \varphi_0^{-1}(V^\star)$ of this set, which includes $\mathbf{X}\setminus U_0$, is polar for the Brownian motion $Z(t),t\ge0$. Therefore, $A(t)$ is almost surely well-defined for any $t\ge0$ if $Z(0) \in \varphi_0^{-1}(V^\star)$, which we will always assume in this section.

\begin{remark}[Geometric interpretation]
    By definition, $\theta=d\arg(\mathrm{det}_{\mathcal J})$ is the pullback under 
    $\mathrm{det}_{\mathcal J}$ of the standard angular form 
    $\mathbf{Im} \left( \frac{dz}{z}\right)$ on $\mathbb{C}^\star$, $A(t)$ coincides with 
    the continuous lift to $\mathbb{R}$ of the angular displacement
    \[
        \arg \mathrm{det}_{ \mathcal J}(Z(t)) - \arg \mathrm{det}_{ \mathcal J}(Z(0)) \pmod{2\pi},
    \]
    that is, with the cumulative winding angle of the planar semimartingale 
    $\mathrm{det}_{ \mathcal J}(Z(t)),t\ge0$ around the origin in $\mathbb{C}$. In $U_0$, $A(t)$ 
    can thus be interpreted as the winding of the Brownian path around the 
    complex hypersurface $\mathcal Z:=\{z\in V:\mathrm{det}_{\mathcal J}(z)=0\}$.
    One can also interpret $\theta$ topologically. Indeed, using  polar decomposition in a Jordan frame, one can see that the integral first cohomology group of $V^\star$ is $\mathbb{Z}$ so that $\theta/(2\pi)$ represents a generator of this cohomology and thus can be interpreted as an index form as in \cite{baudoin2024}. 
\end{remark}

\begin{remark}\label{tube type ass}
The assumption that $V$ is of tube type is essential. Indeed, outside the tube-type case one may still define the
$K$-invariant function $\prod_{j=1}^r\lambda_j$, but it is no longer the
modulus of a holomorphic function on $V$. Accordingly,
$d^c\log\bigl(\prod_{j=1}^r\lambda_j\bigr)$ is not closed in general and
does not define a winding form.
\end{remark}

\begin{lemma}\label{martingale representation for A}
Let $(Z(t))_{t \ge 0}$ be a Brownian motion on $\mathbf{X}$ started in $\varphi_0^{-1}(V^\star)$, and let $\lambda_i(t)$, $1 \le i \le r$, be the spectral values of $Z(t)$. Then, there exists a Brownian motion $(\zeta(t))_{t \ge 0}$ in $\mathbb{R}^r$ such that 
\[
    A(t) = 
        \sum_{i=1}^{r} 
        \int_{0}^{t} \frac{1+\lambda_i^2(s)}{\lambda_i(s)} d\zeta_i(s)
        .
\]
\end{lemma}

\begin{proof}
    The proof is similar to the one of Lemma~4 in \cite{BaudoinReber2026} substituting $-\lambda_i^2$ with $\lambda_i^2$.
    Since $\theta 
    := 
    2 d^c \log \mathcal J$ where $\log \mathcal J$ is smooth on $V^{\star}$, a direct application of Theorem~1 in \cite{BaudoinReber2026} yields that $A$ is a local martingale.
    We then follow the proof of \cref{martingale representation for S}, with $\Phi$ replaced by $2\log\mathcal{J}$.
    By \cref{grad lambda}, for $e=\sum_{i=1}^r \lambda_ie_i$ in $V^{\star}\cap \mathrm{reg}(V)$ we obtain
    \[
    \nabla \log \mathcal J \left(e\right)
        =
        \sum_{i=1}^{r} \frac{1}{\lambda_i}\nabla\lambda_i\left(e\right)
        =
         \sum_{i=1}^{r} \frac{(1+\lambda_i^2)^2}{\lambda_i}e_i
        =
        G\left(e, e\right)e,
    \]
    where the operator $G$ is defined by
    \begin{align*}
        G(e,e)_{\mid V_{ij}}&= (\lambda_i \lambda_j)^{-1}(1+\lambda_i^2)(1+\lambda_j^2)\Id, \quad &&(i\le j)
        \\
        G(e,e)_{\mid V_{i0}}&= \lambda_i^{-1}(1+\lambda_i^2)\Id,
        \\
        G(k\cdot e,k\cdot e)&= k\,G(e,e)\,k^{-1}, \quad &&\forall k \in K.
    \end{align*}
    As $\log \mathcal{J}$ is smooth and $K$-invariant, this formula also holds when $e$ is substituted with any $z\in V^\star$. 

    Using $\theta^{\#}
        =
        J \nabla \log  \mathcal J$,
    the remaining calculation proceeds as in the proof of \cref{martingale representation for S}, with the exact same construction of the Brownian motions $\zeta_i$ but with $\lambda_i/2$ replaced by $(1+\lambda_i^2)/\lambda_i$.
\end{proof}

By contrast to the stochastic area process, the representation of the winding process involves integrands $(1+\lambda_i^2)/\lambda_i$ blowing up both when $\lambda_i$ tends to zero and when $\lambda_i$ tends to infinity. This suggests that the Gaussian martingale-CLT argument is not appropriate here.

\subsection{Characteristic function of the Jordan determinant winding process}

Relying on the representation of the winding process $A$ derived in the last subsection, we now derive a formula for the characteristic function of $A(t)$ for any $t\ge0$.

\begin{proposition}\label{skew product log determinant}
Let $(Z(t))_{t\ge0}$ be a Brownian motion on $\mathbf{X}$ started in $\varphi_0^{-1}(V^\star)$, and let $\lambda_i(t)$, $1\le i\le r$, denote the spectral values of $Z(t)$. Let $(A(t))_{t\ge0}$ be the associated $d^c$ $\log$-determinant form process, and set $\tau_i(t)=\arctan(\lambda_i(t))$. Then the process
\[
    (\tau(t),A(t))_{t\ge0}
\]
is a diffusion with generator
\[
    \frac12\mathcal L_{a,1,0}
    \;+\;
    2\sum_{i=1}^r
    \sin(2\tau_i)^{-2}\frac{\partial^2}{\partial s^2},
\]
where $\mathcal L_{a,1,0}$ is given by \eqref{radial generator}.
\end{proposition}

\begin{proof}
    One can follow the proof of Proposition~2 in \cite{BaudoinReber2026}, replacing $B$ by $B_c$ and $\arctanh$ by $\arctan$.
    By the martingale representation from Lemma~\ref{martingale representation for A}, we obtain
    \[
    \langle A\rangle(t)
    =
    \sum_{i=1}^r\int_0^t
    \left(\frac{1+\lambda_i(s)^2}{\lambda_i(s)}\right)^2ds
    =
    4\sum_{i=1}^r\int_0^t
    \sin(2\tau_i(s))^{-2}\,ds.
    \]
    
    Then, the same orthogonality argument as in \cite{BaudoinReber2026} gives $\langle\tau_i,A\rangle=0$ for every $i$.
    Indeed, at a radial point $e=\sum_j\lambda_j e_j$, the gradients of $\lambda_i$ and $\log|\mathrm{det}_{\mathcal J}|$ belong to the real span of the Jordan frame, so their Hermitian inner product is real.
    Finally, since $(\tau(t))_{t \ge 0}$ is a diffusion with generator $\frac{1}{2}\mathcal L_{a,1,0}$ by Theorem~\ref{spectral diffusion compact} ($b=0$ in the tube case), we obtain the stated generator.
\end{proof}

The Yor transform then allows us to derive the announced formula.

\begin{theorem}
\label{characteristic function dc log det}
For every \(t>0\), \(\alpha>0\), and \(\tau\in\mathcal C\),
\begin{align*}
\mathbb E\left(e^{i\alpha A(t)}\mid \tau(t)=\tau\right)
&=
e^{-2\alpha^2rt}
\mathbb E\left(
\left.
\exp\left\{
-2\alpha^2
\sum_{i=1}^r\int_0^t \cot^2(2\tau_i(s))\,ds
\right\}
\right| \tau(t)=\tau
\right)
\\
&=
e^{
-2 \alpha \left( n  + \alpha r \right)t
}
\prod_{i=1}^r
\left(
\sin(2\tau_i(0))\sin(2\tau_i)
\right)^{\alpha}
\frac{
p_t^{a,\,1+2\alpha,\,0}(\tau(0),\tau)
}{
p_t^{a,\,1,\,0}(\tau(0),\tau)
}.
\end{align*}
Here \(p_t^{k_1,k_2,k_3}\) denotes the heat kernel of
\(\frac12\mathcal L_{k_1,k_2,k_3}\) with respect to the measure
\eqref{compact HO measure}. The same formula holds for every
\(\alpha\in\mathbb R\) upon replacing \(\alpha\) by \(|\alpha|\)---the case \(\alpha=0\) is immediate.
\end{theorem}

\begin{proof}
    We follow the proof of \cref{characteristic function area}, substituting the martingale representation of the area process $S$ of \cref{martingale representation for S} with the one of the Jordan determinant winding process $A$ obtained in \cref{martingale representation for A} and using the generator of the diffusion $(\tau,A)$ obtained in \cref{skew product log determinant} to derive the skew-product representation $(\tau,W_{\langle A \rangle})$, where $W$ is a standard Brownian motion independent of $\tau$. Compared to the afore-mentioned proof, $\langle S\rangle(t)$ is replaced by
    \[
        \langle A\rangle(t)
        =
        4\sum_{i=1}^r\int_0^t\sin(2\tau_i(s))^{-2}\,ds
        =
        4rt + 4\sum_{i=1}^r\int_0^t\cot(2\tau_i(s))^{2}\,ds
        ,
    \]
    so that computations similar to those in the earlier proof can be carried out, defining the local martingale $D_\alpha$ using in the integrand $2\alpha\cot(2\tau_i)$ instead of $-\alpha \tan(\tau_i)/2$.
    By the same boundedness argument it is a true martingale and the transformed multiplicities are $(a,1+2\alpha,0)$.
    Finally, the same heat-kernel comparison concludes the proof, with the additional factor $e^{-2\alpha^2rt}$ coming from $\sin^{-2}(2u)=1+\cot^2(2u)$.
\end{proof}

\begin{remark}[Comparison with the rank-one tube type~I case]
    \label{rk:comparison rank-one tube type I case}
    The tube condition $b=0$ reduces the rank-one case to $V=\mathbb C$, with $\mathbf{X}=\mathbb{CP}^1$ and parameters $r=1$, $a=2$, $\gamma=2$ and $n=1$. The affine coordinate $z$ satisfies
    \[
        \mathcal J(z)=|z|,\qquad \tau=\arctan|z|.
    \]
    Since the Jordan determinant is simply $z$, $A$ records the continuous change of its argument. It is therefore the angular winding considered in \cite[Section~4.1]{BaudoinWang2017}.
    However, note that it does not agree with the specialization to the rank one tube-case of the winding studied in Section~4.3 of \cite{BaudoinWang2021} (we refer to Remark~\ref{rk:comp asympt winding} for more details).
    For $\alpha>0$, Theorem~\ref{characteristic function dc log det} gives, after averaging over the radial endpoint,
    \[
        \mathbb E\left[e^{i\alpha A(t)}\right]
        =e^{-2\alpha(1+\alpha)t}
        \sin(2\tau(0))^\alpha
        \mathbb E_{2,1+2\alpha,0}
        \left[\sin(2\tau(t))^{-\alpha}\right].
    \]
    In the notation of \cite{BaudoinWang2017}, the generator $\frac12\mathcal L_{2,1+2\alpha,0}$ equals $\mathcal L^{\alpha,\alpha}$. Hence this identity is also the one they used in the proof of their Theorem~4.1, with Fourier parameter $\alpha$. 
\end{remark}

\subsection{Asymptotics of the Jordan determinant winding process}

In this last subsection we derive the analogue of Spitzer's Theorem \cite{Spitzer1958} in compact Hermitian symmetric spaces of tube type.

\begin{corollary}\label{Cauchy limit winding}
    As $t\to\infty$, we have the convergence in distribution
    \[
        \frac{1}{t}A(t)
        \;\Longrightarrow\;
        \mathcal C_{2n},
    \]
    where $\mathcal C_s$ denotes the Cauchy distribution with scale
    parameter $s$.
\end{corollary}

\begin{proof}
    The exact same proof as for \cref{Cauchy limit} can be applied, substituting the conditional characteristic function of $S$ from \cref{characteristic function area} by the one of $A$ from \cref{characteristic function dc log det}.
\end{proof}

In the noncompact case, the asymptotics of the Jordan determinant winding process $A^{nc}(t),t\ge0$ is derived in \cite[Corollary~2]{BaudoinReber2026}:
\[
    A^{nc}(t)
    \;\Longrightarrow\;
    \mathcal{C}_{\log\frac{1}{\mathcal J(X(0))}}
    ,
\]
Notice that by contrast to the compact case, there is no $1/t$ factor and the limit distribution depends on the starting point.
We propose a geometric interpretation of this difference:
\begin{itemize}
    \item On the noncompact dual, Brownian motion escapes to infinity and the winding form decays along its path, so that the total quadratic variation of $A$ is finite, i.e. $\langle A^{nc} \rangle (\infty) <\infty$, and the continuity of the path of a Brownian motion finally implies the pathwise existence of a limit for $A$.

    \item In the compact case, the Brownian motion repeatedly approaches the singular sets of the winding form. 
    By the skew-product representation with a Brownian motion independent of the radial process, $A(t)$ is centered Gaussian with variance $\langle A\rangle(t)$ conditionally on $\tau$.
    Since $\langle A\rangle(t)\ge4rt$, for every $R>0$ it holds
    \[
        \mathbb P\bigl(|A(t)|\le R\bigr)
        \le \frac{R}{\sqrt{2\pi rt}}
        \longrightarrow 0.
    \]
    As a consequence, no convergence in distribution is possible without rescaling.
    Finally, with the normalization of Corollary~\ref{Cauchy limit winding}, the winding accumulated during any fixed initial time interval vanishes, while the heat-kernel convergence in Lemma~\ref{lemma cv ratio kernels} removes the dependence on the starting point from the limiting law.
    
\end{itemize}


\begin{remark}[Comparison with other windings in the literature for the Type~I]
    \label{rk:comp asympt winding}
    In rank-one, the tube type case is $\mathbf{X}=\mathbb{CP}^1$ and our Jordan determinant winding coincides with the winding of the affine coordinate studied in Section~4.1 of \cite{BaudoinWang2017}. The scale $2$ in Corollary~\ref{Cauchy limit winding} above agrees with the conclusion of Theorem~4.1 in \cite{BaudoinWang2017}.

    However, as indicated in Remark~\ref{rk:comparison rank-one tube type I case}, the block-determinant winding studied in \cite{BaudoinWang2021} is a different functional, even in rank one, which is also defined beyond the tube type. Indeed, for every rank $r\ge1$, the tube type Grassmannian $\operatorname{Gr}_{\mathbb C}(r,2r)$ of rank $r$ is associated with $V=M_r(\mathbb C)$ and has complex dimension $r^2$. 
    As in \cite{BaudoinWang2021} we represent an element $P\in\operatorname{Gr}_{\mathbb C}(r,2r)$ by an orthonormal frame in $M_{2r,r}(\mathbb C)$ made up of square blocks $(X,Z)\in M_{r}(\mathbb C)$. In the affine chart $U_0\simeq M_{r}(\mathbb C)$, its coordinates are $w=XZ^{-1}$, hence the Jordan determinant can be written, as
    \[
        \det_{\mathcal J}(w)
        =
        \det(w)
        =\frac{\det X}{\det Z}.
    \]
    Denote by $\phi_X$ and $\phi_Z$ the increments of the continuous arguments of the block determinants $\det X$ and $\det Z$, respectively, so that the block-determinant winding $A_{BW}(t),t\ge0$ from \cite{BaudoinWang2021} satisfies $A_{BW}(t) - A_{BW}(0)=\phi_Z(t)$. We then have
    \[
        A(t)=\phi_X(t)-\phi_Z(t).
    \]
    Thus the limit in Corollary~\ref{Cauchy limit winding} concerns the determinant ratio and has scale $2r^2$, while the limit for $A_{BW}(t)/t$ in \cite[Theorem~4.8]{BaudoinWang2021} has scale $r^2$.

    Note that when $(X(t),Z(t))$ is replaced by $(X(t)R(t),Z(t)R(t))$ for a (possibly constant) continuous path $R(t)\in U(r)$, both block determinants $\det X(t), \det Z(t)$ are multiplied by $\det R(t)$. As a consequence, $A$ is solely determined by the Grassmannian path, while $A_{BW}(t),t\ge0$ depends on the chosen lift.
\end{remark}

\begin{remark}[Comparison with partial flag manifolds]
For $\operatorname{Gr}_{\mathbb C}(r,2r)$, the limit in Corollary~\ref{Cauchy limit winding} also follows from \cite[Corollary~3.10]{Kuijper2025}.
Indeed, for $k=1$ and $m=r$, let $\mathfrak a_1,\mathfrak a_2$ denote the two stochastic area processes considered in that reference, then comparing these area forms with ours gives $A=-(\mathfrak a_1+\mathfrak a_2)$.
Their joint convergence after division by $t$ to independent Cauchy laws of scale $r^2$ gives the scale $2r^2$.
\end{remark}

\subsection*{Declaration of generative AI use}

Generative AI tools (GPT~6.1 Sol) were used for proofreading and help with some aspects of the writing like polishing some parts and grammar checks during the final preparation of this manuscript.

\bibliographystyle{plain}
\bibliography{biblio}

\end{document}